\documentclass[10pt,a4paper]{scrartcl}

\usepackage{authblk}
\usepackage{amsmath,amssymb,amsthm}

\usepackage{physics}
\usepackage{hyperref}
\usepackage{autonum}
\numberwithin{equation}{section}
\usepackage{cancel}
\usepackage{todonotes}

\usepackage{url}

\usepackage{tikz-cd}
\usepackage{graphicx}

\usepackage[margin=1in]{geometry}

\usepackage[weather]{ifsym}	%
\newcommand{\vis}{\text{\tiny\HalfSun}}		%

\usepackage{booktabs}

\theoremstyle{plain}
\newtheorem{thm}{Theorem}[section]
\newtheorem*{thm*}{Theorem}
\newtheorem{propn}[thm]{Proposition}
\newtheorem{lem}[thm]{Lemma}
\newtheorem{cor}[thm]{Corollary}
\theoremstyle{definition}
\newtheorem{defn}[thm]{Definition}
\newtheorem{ex}[thm]{Example}
\theoremstyle{remark}
\newtheorem{rmk}[thm]{Remark}

\usepackage{xspace}
\def\sr{sub-Riemannian\xspace}

\def\ph{\varphi}

\def\s{^*}

\def\id{\mathrm{id}}

\def\End{\mathrm{End}}

\def\diam{\mathrm{diam}}

\def\bbR{\mathbb{R}}
\def\bbN{\mathbb{N}}
\def\bbC{\mathbb{C}}
\def\bbS{\mathbb{S}}

\def\bbZ{\mathbb{Z}}
\def\bbT{\mathbb{T}}

\def\cD{\mathcal{D}}

\def\cH{\mathcal{H}}
\def\cL{\mathcal{L}}

\usepackage{mathrsfs}

\DeclareMathOperator{\Dom}{Dom}

\def\xpi{\xrightarrow{\pi}}
\def\vX{\mathfrak{X}}

\DeclareMathOperator{\Lie}{Lie}

\DeclareMathOperator{\di}{div}

\def\fg{\mathfrak{g}}

\definecolor{darkgreenish}{RGB}{45,85,60}

\title{Spectral aspects of magnetic fields via sub-Riemannian geometry}
\author[1]{Martijn Kluitenberg}
\author[2]{Romain Petrides}
\author[3]{Dario Prandi}
\author[1]{Marcello Seri}
\affil[1]{Bernoulli Institute for Mathematics, Computer Science and Artificial Intelligence, University of Groningen, The Netherlands}
\affil[2]{Université Paris Cité and Sorbonne Université, CNRS, IMJ-PRG, F-75013 Paris, France}
\affil[3]{Université Paris-Saclay, CNRS, CentraleSupélec, Laboratoire des signaux et systèmes, 91190, Gif-sur-Yvette, France.}

\date{\today}

\begin{document}

\maketitle

\begin{abstract}
  We show how sub-Riemannian geometry provides a systematic approach to
	bounding the low-lying spectrum of magnetic Laplacians on Riemannian
	manifolds. Given a Hermitian line bundle with connection over a closed
	manifold~$M$, the associated unitary frame bundle~$Q$ carries a natural
	sub-Riemannian structure whose sub-Laplacian decomposes, via Fourier
	analysis on the $U(1)$-fiber, into magnetic Laplacians of varying field
	strength on~$M$. In this way, we obtain a lower bound on the first magnetic
	eigenvalue in terms of the Cheeger constant of~$Q$. We illustrate the
	method on three families of examples: Heisenberg tori and the complex
	Hopf fibration, where the spectrum is known exactly, allowing a
	quantitative assessment of the bounds, and deformed Heisenberg tori,
	where the magnetic field changes sign and classical techniques
	fail to apply.
\end{abstract}

\tableofcontents

\section{Introduction}

On a Riemannian manifold, a magnetic field may be described as the curvature of a Hermitian line bundle with connection, and the associated magnetic Laplacian is the corresponding connection Laplacian.
Its low-lying spectrum is an active subject of research in mathematical physics and differential geometry~\cite{BonalliPrandi2025, ColboisSavo2018, ColboisSavo2021, barilari2025magnetic}, and reflects both local features of the magnetic field and global features of the underlying bundle.
In particular, positivity of the first magnetic eigenvalue can arise from the curvature of the connection, or from the holonomy of a flat connection around non-contractible cycles.
Most of the available lower bounds fall into two complementary settings.
On one side, holonomy-based results such as~\cite{ColboisSavo2021} require the magnetic field to vanish identically, and the techniques do not carry over to nonzero curvature.
On the other side, the curvature-based Bochner--Kodaira estimates~\cite[Appendix]{Montgomery1995} require the field to be nowhere vanishing.
When the field vanishes on a small set or changes sign, these estimates become trivial and the analysis is correspondingly harder.

This paper develops a systematic geometric method for lower bounds on magnetic eigenvalues.
The main ingredient is the recently introduced sub-Riemannian Cheeger inequality~\cite{Kluitenberg_2025}, which can be adapted to yield explicit bounds on the low-lying magnetic spectrum.
The method applies in particular when the curvature vanishes or changes sign, provided that the associated horizontal distribution remains bracket-generating.
\medskip

Rather than working directly with the magnetic Laplacian on the base manifold, we lift the problem to the principal $U(1)$-bundle associated with the magnetic line bundle.
A principal connection defines on the total space a sub-Riemannian structure, whose horizontal distribution is the kernel of the connection form.
The corresponding sub-Laplacian decomposes into Fourier modes along the circle fibers, and the operator on the $k$th mode is precisely the magnetic Laplacian associated with the $k$th tensor
power of the line bundle.
This point of view was introduced in~\cite{Montgomery1995} and is by now classical in magnetic and sub-Riemannian geometry.
Our contribution is to recognize that this Fourier decomposition can be combined with the sub-Riemannian Cheeger inequality~\cite{Kluitenberg_2025} so that lower bounds on magnetic eigenvalues follow from the sub-Riemannian geometry of the total space.

We need to be careful here with the specifics of the operators we are interested in, since the relevance of the result strictly depends on the type of boundary conditions under consideration.
In the Dirichlet case, the diamagnetic inequality implies that the bottom of the lifted spectrum comes from the zero Fourier mode, so a lower bound for the first Dirichlet eigenvalue of the lifted sub-Laplacian would be trivial and could not isolate a nonzero magnetic mode.
In the Neumann case, and similarly on closed manifolds, both the zero mode and the full lifted operator have lowest eigenvalue zero, and the first nontrivial eigenvalue of the lift controls the first magnetic eigenvalue.
In this setting, a Cheeger inequality on the total space becomes meaningful, as we discuss in detail in Sections~\ref{sec:magn-ex} and~\ref{sec:b-field-mfd}.

Before stating our main result, let us briefly recall the key notions from \sr geometry that will appear throughout this paper; we refer to~\cite{ABB19} for a comprehensive treatment.
A \emph{\sr structure} on a smooth manifold $Q$ is a triple $(Q, \cD, g_\cD)$, where $\cD \subseteq TQ$ is a smooth constant-rank subbundle of the tangent bundle, called the \emph{(horizontal) distribution}, and $g_\cD$ is a smoothly varying inner product defined on the fibers of $\cD$.
The distribution is said to be \emph{bracket-generating} (or to satisfy the H\"ormander condition) if iterated Lie brackets of sections of~$\cD$ span the full tangent space at every point, i.e.\ $\Lie_q(\cD) = T_qQ$ for all $q \in Q$.
Given a volume form $\mu$ on $Q$, the \emph{horizontal gradient} $\nabla_H u$ of a smooth function $u$ is the unique section of $\cD$ satisfying $g_\cD(\nabla_H u, V) = Vu$ for every section $V$ of $\cD$, and the \emph{sub-Laplacian} is the second-order operator $\Delta = \di_\mu \nabla_H$.

Our main result is Theorem~\ref{thm:magnetic-main-result}, reported in a simplified version below: a lower bound on the first magnetic eigenvalue in terms of the Cheeger constant of the corresponding principal bundle. In Section~\ref{sec:fourier} we then also explain a possible way to explicitly estimate the Cheeger via isoperimetric inequalities of Santal\'o type for constant-rank sub-Laplacians. In the final section we also show an alternative method, more tailored to the specific example.

\begin{thm*}[Informal version of Theorem~\ref{thm:magnetic-main-result}]
	Let $Q \to (M,g)$ be a real-analytic principal $U(1)$-bundle over an oriented closed real-analytic Riemannian manifold with a real-analytic principal connection $A \in \Omega^1(Q;\bbR)$. Assume that the sub-Riemannian structure given by
	\begin{equation}
		\cD_q = \ker (A_q), \qquad q \in Q
	\end{equation}
	is bracket-generating. Then the first magnetic eigenvalue of the magnetic Laplacian on $M$ satisfies
	\[
		\lambda^{\text{mag}}_1(M) \geq \lambda_2(Q) \geq \tfrac{1}{4}\, h(Q)^2,
	\]
	where $\lambda_2(Q)$ is the first nontrivial eigenvalue of the sub-Laplacian on $Q$ and $h(Q)$ is the Cheeger constant of the sub-Riemannian manifold~$Q$.
\end{thm*}

The first inequality follows from the decomposition of the sub-Laplacian into fiberwise Fourier modes. The second is a sub-Riemannian Cheeger inequality.

As we briefly mentioned, there exists other approaches to bounding the first magnetic eigenvalue: for instance, the diamagnetic inequality gives $\lambda_1^D(M;B) \geq \lambda_1^D(M)$ in the Dirichlet case~\cite{LiebLoss}, and recent works like~\cite{ColboisSavo2018, ColboisSavo2021} provide bounds in terms of the magnetic field strength and the geometry of $M$.
The advantage of our approach is that it produces Neumann bounds, which are less accessible by direct methods, and that it uses the bundle structure systematically, shifting the analysis to the total space $Q$.
This increased generality comes with a price to pay in terms of sharpness: as in the Riemannian case, part of the loss is unavoidable due to the squaring of the Cheeger constant in the eigenvalue bound, see the discussion around Buser's inequality \eqref{eq:buser} in Remark~\ref{rmk:ev-order}.

In the last section of the paper, we give a proof-of-concept of the result in three families of examples: standard Heisenberg tori, the complex Hopf fibration, and $\phi$-deformed Heisenberg tori. In the first two cases the spectrum is known exactly, allowing a quantitative assessment of the bounds: for the Heisenberg tori, the Cheeger bound captures the correct decay of the spectral gap in the deformation parameter, while for the Hopf fibration the Cheeger constant can be computed exactly, providing an example in which the loss of sharpness is entirely due to the Cheeger inequality itself.
For the deformed Heisenberg tori, the magnetic field changes sign, the spectrum is not explicitly known and the Bochner--Kodaira bounds are trivial, yet our method still produces an explicit lower bound. See Table~\ref{tab:comparison} in Section~\ref{sec:ex} for a summary.
It has to be said that all the methods we could find to estimate the Cheeger constant also lend themselves to obtaining direct eigenvalue bounds (see Remark~\ref{rmk:deformed-horizontal-transport-L2}), leaving open the question of whether there are examples in which our technique is effective and simpler than a direct estimate.
In any case, we expect that these results can be sharpened and that similar explicit bounds hold for a larger class of examples. Moreover, as we observe below, we think that this point of view provides a viable way to generalize the analysis to more general settings.
\medskip

Before entering in such discussion, let us put our results in a broader context.
The interplay between magnetic spectra and topology is already visible for closed magnetic potentials on multiply connected domains.
In this setting the magnetic field vanishes, but non-integral fluxes prevent the connection from being globally gauge equivalent to the trivial one.
Colbois and Savo obtained sharp lower bounds for the first magnetic Neumann eigenvalue on Riemannian cylinders~\cite{ColboisSavo2018}, linking the spectral gap to the distance of the magnetic flux from the integers.
They also derived lower bounds for planar multiply connected domains in terms of the fluxes around the holes and quantitative geometric data, notably the ratio between minimal and maximal widths~\cite{ColboisSavo2021}.
These results show that, under magnetic Neumann boundary conditions, a spectral gap may be generated from topology even when the magnetic field is identically zero.
This is different from the Dirichlet case, see for instance~\cite{Boscain_2015}, where the distance of the flux from the integers affects the nature and the location of the spectrum but in all cases
it accumulates at $0$.

A complementary line of work concerns geometric estimates in the presence of nonzero curvature, as is the case for this paper. Colbois and Savo established upper bounds for magnetic eigenvalues on compact Riemannian manifolds, as well as sharp estimates in the flat case~\cite{ColboisSavo2018}.
More generally, magnetic spectral bounds may depend on the size of the curvature, on the geometry of the base manifold, and on the gauge-equivalence class of the connection; see, for instance,
\cite{Ballmann2003,ColboisSavo2018,ColboisSavo2021,barilari2025magnetic}.

Particularly close to the present work, and in some sense a bridge between the cases described above, is~\cite{BonalliPrandi2025}: in Corollary~3.1 the authors obtain upper bounds for Aharonov--Bohm magnetic eigenvalues in the contact case, closely related to our setting (see Remark~\ref{rmk:contact-geom}), and the discussion in their Section~4.1 is closely connected with the one in Section~\ref{sec:curvU1}.
\medskip

Our approach suggests an interesting extension where one replaces the free circle action on $Q$ by a locally free one. The quotient is then an orbifold, and when the base is a closed oriented surface orbifold, the corresponding circle bundle can have nonintegral rational Chern number. Since $Q$ remains smooth, one can ask whether the Fourier modes of its horizontal sub-Laplacian yield Cheeger-type bounds for magnetic Laplacians on the quotient orbifold. We leave this question for future work.

Two further natural directions are a sub-Riemannian analogue of Buser's inequality \eqref{eq:buser}, which would clarify how much of the loss of sharpness of our bounds is intrinsic to the Cheeger constant, and equivariant refinements of the Cheeger problem, restricting the infimum to action-invariant separating hypersurfaces in order to obtain $k$-dependent bounds, see the discussion in Section~\ref{sec:ex}.
\bigskip

This paper is organized as follows. In Section~\ref{sec:magn-ex}, we present a detailed motivating example to explore the definitions of magnetic fields. We then define magnetic fields on manifolds in terms of Hermitian line bundles with connection (Section~\ref{sec:clb}) and principal $U(1)$-bundles (Section~\ref{sec:curvU1}), recall the standard correspondence between these descriptions, and relate the sub-Laplacian to the magnetic Laplacian. Next, we use Cheeger-type inequalities to derive lower bounds for magnetic eigenvalues (Section~\ref{sec:fourier}). In the K\"ahler setting, we recall analogous bounds by a more algebraic argument (Section~\ref{sec:algebraic}). Finally, in Section~\ref{sec:ex}, we apply these methods to standard and $\phi$-deformed Heisenberg tori and to the complex Hopf fibration.
\bigskip

Throughout the paper, we adopt the Einstein summation convention: repeated upper and lower indices are implicitly summed over their range.

\paragraph{Acknowledgements.}
The research of M.~Kluitenberg was supported by NWO project OCENW.KLEIN.375.

\section{A motivating example: $U \times \bbS^1$}\label{sec:magn-ex}

Let $U$ be a sufficiently regular (say $C^2$) bounded domain in $\bbR^n$, $n \ge 2$, and let $A \in \Omega^1(U)$ be a magnetic vector potential, with associated magnetic field $B = dA$.
The magnetic Laplacian on $U$ with vector potential $A$ is the second-order operator defined on test functions $u \in C^\infty_c(U)$ by
\begin{equation}
	\Delta_A u = \sum_{j = 1}^n \left( \pdv{x^j} - i A_j(x) \right)^2 u.
\end{equation}
We let the Dirichlet and Neumann magnetic Laplacians be the self-adjoint extensions of $\Delta_A$ with Dirichlet and magnetic Neumann boundary conditions, respectively \cite{LiebLoss}.
Namely,
\begin{equation}
	\label{eq:magnetic-laplacian-domains-eucl}
	\Dom(\Delta_A^D) = \{ u \in H^2_A(U) : u|_{\partial U} = 0 \}, \qquad
	\Dom(\Delta_A^N) = \{ u \in H^2_A(U) : \nabla^A_{\vb{n}_E} u = 0 \text{ on } \partial U \},
\end{equation}
Here, $H_A^2(U)$ is the magnetic Sobolev space, $\vb{n}_E$ is the Euclidean normal to $\partial U$, and $\nabla^A_{\vb{n}_E} u = \langle \nabla u - i A u, \vb{n}_E \rangle$ is the magnetic normal derivative. We denote by $\sigma(-\Delta_A^D)$ and $\sigma(-\Delta_A^N)$ the spectra of these operators.

In this section, we show an example of how the spectral geometry for sub-Riemannian manifolds can be used to study magnetic Laplacians.
The main idea is that a magnetic field $A$ on an open, bounded domain $U \subseteq \bbR^n$ can be lifted to a sub-Riemannian structure one dimension higher.
Here, we do the lifting procedure in a rather naive way, see Section \ref{sec:b-field-mfd} for a more general geometric procedure.

Consider the product manifold $Q = U \times \bbS^1$ and denote the coordinate on the circle by $z$. On $Q$, define the vector fields
\begin{equation}
	\label{eq:vfs}
	X_j = \pdv{x^j} - A_j(x^1 , \dots , x^n) \pdv{z}.
\end{equation}
These vector fields define a corank $1$ distribution $\mathcal D=\operatorname{span}\{X_1,\ldots,X_n\}\subset TQ$, which may or may not be bracket-generating, that we endow with the metric $G$ rendering the $X_j$'s orthonormal.
Considering the volume form $\mu = dx^1 \wedge \dots \wedge dx^n \wedge dz$, the sub-Laplacian associated with the sub-Riemannian manifold $(Q, \mathcal D, G)$ is then the non-positive operator defined by
\begin{equation}
	\Delta u = \di_\mu \nabla_H u = \sum_{j = 1}^n X_j^2 u = \sum_{j = 1}^n \left( \pdv{x^j} - A_j(x) \pdv{z} \right)^2 u, \qquad u\in C^\infty_c(Q).
\end{equation}
Here, no first-order terms appear because the vector fields $X_i$ are divergence-free w.r.t.~$\mu$.

Observe that, since $A$ depends only on $x$, the vector field $\pdv{z}$ commutes with the sub-Laplacian $\Delta$. As a consequence, the latter diagonalizes w.r.t.~the following Fourier series decomposition:
\begin{equation}
	\label{eq:decomposition}
	u(x,z) = \sum_{m \in \bbZ} e^{imz} u_m(x).
\end{equation}
Namely, we have the following.

\begin{propn}
	\label{prop:fiber-decomposision}
	Let $\Delta_{mA}$ be the magnetic Laplacian on $U$ with vector potential $mA$.
	Then, with respect to decomposition \eqref{eq:decomposition}, we have
	\begin{equation}\label{eq:ex-fiber-decomposision}
		\Delta = \bigoplus_{m \in \bbZ} \Delta_{mA}.
	\end{equation}
\end{propn}

\begin{proof}
	It suffices to prove that the action on the $m$\textsuperscript{th} fiber of $X_j^2$ is
	\begin{equation}
		\label{eq:decomposition-Xj2}
		X_j^2 \left( e^{imz} u_m(x) \right) = e^{imz}\left( \pdv{x^j} - im  A_j(x)\right)^2 u_m(x)
	\end{equation}
	To this aim, we start by observing that
	\begin{equation}
		X_j (e^{imz} u_m) = e^{imz} (\partial_j - im A_j) u_m.
	\end{equation}
	Iterating this operator yields
	\begin{equation}
		X_j^2 \left( e^{imz} u_m \right) = X_j \left( e^{imz} (\partial_j - im A_j) u_m \right) = e^{imz} (\partial_j - im A_j)^2 u_m,
	\end{equation}
	from which \eqref{eq:decomposition-Xj2} follows immediately.
\end{proof}

We are particularly interested in spectral properties of the sub-Laplacian $\Delta$ on $Q$.
To have a well-defined spectrum, we have to pick boundary conditions on $\partial Q = \partial U \times \bbS^1$ (i.e., we have to select a self-adjoint extension of $\Delta$).
Two natural choices are the Dirichlet and Neumann sub-Laplacians, which we denote by $\Delta^D$ and $\Delta^N$ respectively.
Assuming that $U$ be sufficiently smooth (say $C^2$), their domains are given by
\begin{equation}
	\Dom(\Delta^D) = \{ u \in H^2(Q) : u|_{\partial Q} = 0 \},
	\quad \text{and}\quad
	\Dom(\Delta^N) = \{ u \in H^2(Q) : G(\nabla_H u, \vb{n}_H) = 0 \text{ on } \partial Q \}.
\end{equation}
Here, $\vb{n}_H$ is the horizontal normal to $\partial Q$, defined as the only vector in $\mathcal{D}$ that is orthogonal to $T(\partial Q)$ and points outside of $Q$.
We have the following extension of Proposition~\ref{prop:fiber-decomposision}.
\begin{propn}\label{propn:magnetic-n-bc}
	The Dirichlet and Neumann sub-Laplacians decompose as
	\begin{equation}
		\Delta^D = \bigoplus_{m \in \bbZ} \Delta_{mA}^D,
		\qquad\text{and}\qquad
		\Delta^N = \bigoplus_{m \in \bbZ} \Delta_{mA}^N,
	\end{equation}
	where  $\Delta_{mA}^\bullet$ is the magnetic Laplacian with vector potential $mA$ and magnetic Dirichlet or Neumann boundary conditions, defined in \eqref{eq:magnetic-laplacian-domains-eucl}.
\end{propn}
\begin{proof}
	The decomposition of the Dirichlet sub-Laplacian follows immediately from the fact that the Fourier decomposition \eqref{eq:decomposition} preserves the Dirichlet boundary condition.
	Let us now focus on the Neumann sub-Laplacian.

	Observe that we have a one-to-one correspondence between vector fields $V$ on $\mathbb{R}^n$ and horizontal vector fields $\tilde V$ on $Q$, given by $G(\tilde V, X_j)=\langle V, \pdv{x^j} \rangle$ for any $j=1,\ldots,n$, where $\langle \cdot, \cdot \rangle$ is the Euclidean inner product on $\bbR^n$.
	Explicitly, we have
	\begin{equation}
		V = \sum_{j=1}^n V^j \pdv{x^j} \in \mathfrak{X}(\bbR^n) \quad \leftrightarrow \quad
		\tilde V = \sum_{j=1}^n V^j X_j \in \mathcal D.
	\end{equation}
	Letting $\nabla$ be the Euclidean gradient on $U$, it follows that we have
	\begin{equation}
		\label{eq:m-grad}
		G(\nabla_H (e^{imz} u_m), \tilde V) = e^{imz} \left( \langle  \nabla u_m, V \rangle - im A(V) u_m \right), \qquad \forall m\in \mathbb{Z}.
	\end{equation}

	Let $\varphi\in C^\infty(\mathbb{R}^n)$ be a local defining function for $\partial U$, i.e., locally we have $\partial U= \varphi^{-1}(0)$ and $\nabla \varphi \neq 0$ on $\partial U$.
	Then, $\tilde\varphi:Q\to \mathbb{R}$ defined by $\tilde\varphi(x,z)=\varphi(x)$ is a local defining function for $\partial Q$. Hence $\tilde\varphi$ has only the $m=0$ component in the Fourier decomposition, and by \eqref{eq:m-grad} it follows that $\widetilde{\vb{n}_E}=\vb{n}_H$.

	Then, again by \eqref{eq:m-grad}, we have
	\begin{equation}
		G(\nabla_H(e^{imz}u_m), \vb{n}_H) = 0, \quad \text{ on } \partial Q
		\iff
		\langle \nabla u_m, \vb{n}_E \rangle = imA(\vb{n}_E), \quad \text{ on } \partial U.
	\end{equation}
	The statement follows since the r.h.s.~above is exactly the magnetic Neumann boundary condition $\nabla^{mA}_{\vb{n}_E} u_m = 0$.
\end{proof}

We denote by $\sigma(-\Delta^\bullet)$ the spectrum of the sub-Laplacian with either Dirichlet or Neumann boundary conditions.
Because of the previous result, the spectrum of the sub-Laplacian on $Q$ decomposes into the union
\begin{equation}
	\sigma(- \Delta^\bullet) = \bigcup_{m \in \bbZ} \sigma(-\Delta^\bullet_{mA}),
\end{equation}
Letting $\lambda_i^\bullet(U; mA)$ (resp.~$\lambda_i^\bullet(U)$) denote the $i$\textsuperscript{th} eigenvalue of the magnetic Laplacian $\Delta_{mA}^\bullet$ on $U$ (resp.~of the standard Laplacian $\Delta_0^\bullet$), we can represent this decomposition as follows:
\begin{table}[!ht]
	\centering
	\begin{tabular}{l l l l l l}
		\toprule
		        & $k = 1$                   & $k = 2$                   & $k = 3$                   & $k = 4$                   & \dots \\
		\midrule
		$m = 0$ & $\lambda_1^\bullet(U)$    & $\lambda_2^\bullet(U)$    & $\lambda_3^\bullet(U)$    & $\lambda_4^\bullet(U)$    & \dots \\
		$m = 1$ & $\lambda_1^\bullet(U;A)$  & $\lambda_2^\bullet(U;A)$  & $\lambda_3^\bullet(U;A)$  & $\lambda_4^\bullet(U;A)$  & \dots \\
		$m = 2$ & $\lambda_1^\bullet(U;2A)$ & $\lambda_2^\bullet(U;2A)$ & $\lambda_3^\bullet(U;2A)$ & $\lambda_4^\bullet(U;2A)$ & \dots \\
		\dots   & \dots                     & \dots                     & \dots                     & \dots                     & \dots \\
		\bottomrule
	\end{tabular}
	\caption{Decomposition of the spectrum of the sub-Laplacian on $Q$ into fibers.}
	\label{tab:decomposition}
\end{table}

Our aim is to exploit the above decomposition, together with known lower bounds on eigenvalues of the sub-Laplacian, in order to find nontrivial lower bounds on the magnetic eigenvalues $\lambda_1^\bullet(U; mA)$.
As we will see, the choice of boundary conditions is crucial for this approach to work.

Let us focus on Dirichlet boundary conditions. In this case, by the diamagnetic inequality \cite[Section 7.21]{LiebLoss}, we have $\lambda_1^D(U; mA) \geq \lambda_1^D(U)$ for every $m$.
It follows that the smallest number appearing in Table~\ref{tab:decomposition} is $\lambda_1^D(U)$.
More precisely, we have
\begin{equation}
	\lambda_1^D(Q) = \min_{m \in \bbZ} \lambda_1^D(U; mA) = \lambda_1^D(U).
\end{equation}
Hence, lower bounds on $\lambda_1^D(Q)$ will not give any information about the magnetic eigenvalues $\lambda_1^D(U; mA)$ for $m \neq 0$.

Thus, from now on, we focus on the Neumann case. As we have just seen (Proposition \ref{propn:magnetic-n-bc}), this means we are considering magnetic Neumann boundary conditions on the base space $U$. In this case, the first sub-Riemannian eigenvalue $\lambda_1^N(Q)$ as well as the first Neumann eigenvalue $\lambda_1^N(U)$ are both zero. Hence, we need to look at the second eigenvalue in the decomposition, which can either be $\lambda_2^N(U)$ or $\lambda_1^N(U;A)$. In either case, we note that
\begin{equation}
	\lambda_1^N(U;A) \geq \lambda_2^N(Q).
\end{equation}
It follows that to lower bound $\lambda_1^N(U;A)$ it suffices to lower bound $\lambda_2^N(Q)$.
Such lower bounds, generalizing the Riemannian Cheeger inequality, have recently been obtained in \cite{Kluitenberg_2025}.
The following result is a restatement of \cite[Theorem~1.1]{Kluitenberg_2025} to the present setting.

\begin{thm}[Neumann-Cheeger inequality]\label{thm:neumann-cheeger}
	Let $Q$ be a manifold endowed with \emph{analytic} bracket-generating sub-Riemannian structure and measure $\omega$. Consider a connected bounded domain $\Omega \subseteq Q$ with piecewise smooth boundary.
	Then, the second Neumann eigenvalue $\lambda_2^N(\Omega)$ of the sub-Laplacian w.r.t.~the measure $\omega$ satisfies
	\begin{equation}
		\lambda_2^N(\Omega) \geq \frac{1}{4}h_N(\Omega)^2,
		\qquad
		\text{where}
		\qquad
		h_N(\Omega) = \inf_\Sigma \frac{\sigma(\Sigma)}{\min \{ \omega(\Omega_1) , \omega(\Omega_2) \}},
	\end{equation}
	and the infimum is taken over all piecewise smooth hypersurfaces $\Sigma \subseteq \Omega$ that separate $\Omega$ into two disjoint open sets $\Omega_1$ and $\Omega_2$.
	Here, $\sigma$ is the induced surface measure.
\end{thm}

\begin{rmk}\label{rmk:real-analyticity}
	The analytic assumption is not necessary if $\dim Q=2$.
	We have to require it, since in our case the total space $Q=U\times \bbS^1$ has topological dimension $n + 1\ge 3$.
	Whether the Cheeger inequality extends to the smooth category in dimensions $d > 2$ is currently an open question.
	See discussion in \cite{Kluitenberg_2025}.
\end{rmk}

\begin{rmk}
	The bracket generating assumption is quite natural in our setting. Indeed, letting $B_{ij}$ denote the components of the magnetic field $B = dA$, we have
	\begin{equation}
		[X_i , X_j] = -B_{ij} \pdv{z}, \qquad i,j=1,\ldots,n.
	\end{equation}
	Since $\pdv{z}$ is the only missing direction, it follows that a non-vanishing magnetic field defines a bracket-generating structure.
	More generally, even if $B$ vanishes somewhere, the structure is still bracket-generating as long as this vanishing is not of infinite order.
	Indeed, e.g.,
	\begin{equation}
		[X_i,[X_i,X_j]] = - \pdv{B_{ij}}{x^i} \pdv{z}.
	\end{equation}
	The case where $n=2$ and $B$ vanishes non-degenerately along a curve is studied in \cite{Montgomery1995}.
	Non-vanishing vector potentials yielding zero magnetic fields are known as Aharonov--Bohm potentials \cite{Aharonov1959}.
	The corresponding spectral properties have been studied, for example, in \cite{goleniaSPECTRAL2008,Boscain_2015,ColboisSavo2021,BonalliPrandi2025}. More work is needed to strengthen sub-Riemannian techniques in order to study these vector potentials.
\end{rmk}

With all these considerations in mind, we can state the following intermediate result in the case of magnetic fields on $U \subseteq \bbR^n$:

\begin{thm}
	\label{thm:magnetic-lower-bound-simple-case}
	Let $U \subseteq \bbR^n$ be a bounded domain equipped with a magnetic vector potential $
		A  = A_j(x^1 , \dots , x^n) \; dx^j \in \Omega^1(U)
	$
	and magnetic field $B = dA$. Assume that $A$ is real-analytic and that the sub-Riemannian structure generated on $Q = U \times \bbS^1$ is bracket-generating. Then, we have
	\begin{equation}
		\lambda_1^N(U;A) \geq \lambda_2^N(Q) \geq \frac{1}{4} h_N(Q)^2.
	\end{equation}
\end{thm}

\begin{rmk}
	The space $Q$ arising in this way always has a non-empty boundary component, making it difficult to analyze its Cheeger constant in a geometric way.
	Thus, the trick of lifting the magnetic field to a sub-Riemannian structure one dimension higher seems most useful when $U$ is replaced by a closed manifold $M$.
	However, in this case the magnetic fields defined by global vector potentials $A\in \Omega^1(M)$ are very special.
	For example, a simple application of Stokes' Theorem yields that
	\begin{equation}
		\oint_M B = \oint_M dA = 0.
	\end{equation}
	In particular, no nonvanishing constant magnetic field can be produced in this way.
	For this reason, in the following we consider magnetic fields as arising from connections on (complex) line bundles $L \to M$.
\end{rmk}

\section{Magnetic fields on manifolds}\label{sec:b-field-mfd}

In what follows, we present two equivalent descriptions of magnetic fields on an oriented Riemannian manifold $(M,g)$. In Section~\ref{sec:clb} we realize the magnetic field as the curvature of a Hermitian line bundle with connection. Then, in Section~\ref{sec:curvU1}, we reformulate it in terms of the curvature of a principal $U(1)$-connection, from which the sub-Riemannian structure of interest to us arises.

\subsection{Complex line bundles}\label{sec:clb}

A triple $(L,h,\nabla)$ consisting of a complex line bundle\footnote{We recall that a \emph{complex line bundle} over $M$ is a smooth fiber bundle $L \xpi M$ whose fibers are isomorphic to $\bbC$ and whose transition functions take values in $\bbC^* = \mathrm{GL}(1,\bbC)$.} $L \xpi M$, Hermitian metric $h$ on the bundle $L$, and a connection $\nabla : \Gamma(L) \to \Omega^1(M;L)$ compatible with $h$ is called a \emph{Hermitian line bundle with connection} (HLBC).
Observe that, identifying $\Omega^1(M;L) = \Gamma(T^*M \otimes L)$, the connection $\nabla$ is a first-order differential operator between the Hermitian vector bundles $L$ and $T^*M \otimes L$.
The curvature of $\nabla$ is the $\End(L)$-valued 2-form $F(\nabla) \in \Omega^2(M;\End(L))$ given by\footnote{Here, following a standard convention, we denote by $\nabla_X:\Gamma(L) \to \Gamma(L)$ the covariant derivative in the direction of $X \in \vX(M)$. That is, $\nabla_X s = \nabla s(X)$ for any section $s \in \Gamma(L)$.}
\begin{equation}
	F(\nabla)(X,Y) = \nabla_X\nabla_Y - \nabla_Y\nabla_X - \nabla_{[X,Y]}, \qquad X,Y \in \vX(M).
\end{equation}
Since $\End(L)$ is trivial for any line bundle $L$, we can identify $F(\nabla)$ with a complex-valued 2-form on $M$.

\begin{defn}
	\label{def:magnetic-field}
	A \emph{magnetic field} on $M$ is a closed 2-form $B \in \Omega^2(M)$ such that $-iB$ is the curvature of some HLBC $(L,h,\nabla)$ on $M$.
	The associated magnetic Laplacian is the operator $-\Delta = \nabla\s \nabla$, where $\nabla\s$ is the formal adjoint of $\nabla$.
\end{defn}

Observe that the curvature $F(\nabla)$ is closed by the Bianchi identity (see e.g.\ \cite[Example 3.3.20]{Nic}) and skew-symmetric by compatibility with a Hermitian metric. It follows that $F(\nabla)$ is purely imaginary, and thus that $B = i F(\nabla)$ is always a closed real 2-form.
It is well known (see e.g.\ \cite[Section 10.4]{Nic}) that, when $M$ is a closed manifold, this operator is essentially self-adjoint and its spectrum $\sigma(-\Delta)$ is discrete.

\begin{ex}[Trivial line bundle]
	\label{ex:trivial-line-bundle}
	Let $L = M \times \bbC$. The space of sections $\Gamma(L)$ can be identified with complex-valued functions $s : M \to \bbC$. As each fiber $L_q$ is canonically identified with $\bbC$, there is a Hermitian metric
	\begin{equation}
		h_q(s_1 , s_2) = s_1(q) \cdot \overline{s_2(q)}
	\end{equation}
	defined for $q \in M$ and sections $s_1 : M \to \bbC$. In this case the flat connection is $d : \Gamma(L) \to \Omega^1(L) \simeq \Omega^1(M;\bbC)$ and any other connection on $L$ looks like $\nabla = d + \alpha$ for $\alpha$ some $\End(L)$-valued 1-form (see e.g.\ \cite[Chapter 22]{TuDG}). By the triviality of $\End(L)$, we may interpret $\alpha$ as a complex-valued 1-form, and the connection acts as
	\begin{equation}
		\nabla_X s = Xs + \alpha(X) \cdot s, \qquad \forall \; X \in \vX(M).
	\end{equation}
	Imposing the compatibility of $\nabla$ with the Hermitian metric $h$ (i.e., $Xh = h(\nabla_X\cdot, \cdot) + h(\cdot, \nabla_X\cdot)$) forces the 1-form $\alpha$ to be purely imaginary.
	The vector potential $A=i\alpha$ is hence a real 1-form, and the connection acts as $\nabla^A = d - iA$.
	Standard computations show that the corresponding magnetic field is indeed
	\begin{equation}
		B = i F(d - iA) = dA.
	\end{equation}
	Observing that $(\nabla^A)\s = d\s + i \langle A, \cdot \rangle$, one derives that the associated magnetic Laplacian is given by
	\begin{equation}\label{eq:magnetic-laplacian-manifolds}
		\Delta_A u = -(\nabla^A)\s \nabla^A u = \Delta u + iu d\s A - 2i \langle A, du \rangle - u |A|^2, \qquad \forall \; u \in C^\infty(M;\bbC).
	\end{equation}
\end{ex}

The following classical result (see \cite{Asch1994} or \cite[Section 2]{Kostant1970}) answers two natural questions: (i) which closed 2-forms $B$ can be realized as magnetic fields, and (ii) how many HLBCs $(L,h,\nabla)$ are there such that $B = i F(\nabla)$?

\begin{thm}
	\label{thm:existence-uniqueness}
	Let $B$ be a closed 2-form on a compact manifold $M$. Then, we have the following:
	\begin{enumerate}
		\item There exists an HLBC $(L,h,\nabla) \to M$ such that $B = i F(\nabla)$ if and only if $B/2\pi$ is integral. That is, if and only if for every smooth closed 2-cycle $c$ in $M$ we have
		      \[
			      \frac{1}{2 \pi} \oint_{c} B \in \bbZ.
		      \]

		\item If $B/2\pi$ is integral, the set of equivalence classes of HLBCs\footnote{Two HLBCs are equivalent if there is an isomorphism of vector bundles between them that respects the connection and the Hermitian structure.} satisfying $B = i F(\nabla)$ is in bijection with the cohomology group $H^1(M,\bbS^1)$.

		\item If $B/2\pi$ is integral, given a fixed HLB $(L,h) \to M$ the set of equivalence classes of compatible connections\footnote{That is, compatible connections $\nabla$ and $\nabla'$ such that $(L,h,\nabla)$ is equivalent to $(L,h,\nabla')$.} such that $B = i F(\nabla)$ is in bijection with the quotient group $H^1(M,\bbR)/H^1(M,\bbZ)$.
	\end{enumerate}
\end{thm}

\begin{ex}\label{ex:magnetic-quantized}
	Consider $M = \bbS^2$.
	Since the cohomology groups $H^1(\bbS^2 , \bbS^1)$ and $H^1(\bbS^2, \bbR) / H^1(\bbS^2 , \bbZ)$ are both trivial, there is only one (equivalence class of) HLBC realizing any magnetic field $B$ with $B/2\pi$ integral.
	This corresponds to the quantization of magnetic monopoles studied by Dirac \cite{Dirac1931}.
	For a flux $\frac{1}{2\pi}\oint_{\bbS^2} B = k$, the underlying line bundle is the $k$-th tensor power of the tautological line bundle over $\bbS^2 \simeq \bbC P^1$.
	We describe the case $k=1$, the Hopf fibration, explicitly in Example~\ref{ex:hopf} below.

	On the torus $M = \bbT^2$, the total flux is similarly quantized, but we have $H^1 (\bbT^2, \bbR) = \bbR^2$ and $H^1(\bbT^2,\bbZ) = \bbZ^2$ and hence $H^1(\bbT^2,\bbS^1) = \bbT^2$. There are hence inequivalent HLBCs leading to the same magnetic field. We study an example of a possible magnetic field on the torus in Section \ref{sec:heisenberg-tori}.
\end{ex}

\paragraph{Tuning the magnetic field strength.}
Let $(L,h,\nabla) \to M$ be an HLBC. Recall that $L^{\otimes k}$ is again a line bundle for any integer $k \in \bbZ$, where $L^{-1}$ should be interpreted as the dual bundle $L\s$~\cite[Section 1.2]{Morin20}.
For $k > 0$, these bundles carry canonical Hermitian metrics given by
\begin{equation}
	h_k(s_1 \otimes \dots \otimes s_k , t_1 \otimes \dots \otimes t_k) = \prod_{j = 1}^{k} h(s_j, t_j), \qquad \forall \; s_j, t_j \in \Gamma(L),
\end{equation}
and for $k < 0$ we have the canonically defined dual metric \cite[Problem 7-3]{LeeCM}. There are also canonical choices of compatible connections defined by the Leibniz rule
\begin{equation}\label{eq:nabla-k}
	\nabla_k (s_1 \otimes \dots \otimes s_k) = (\nabla s_1) \otimes \dots \otimes s_k + \dots + s_1 \otimes \dots \otimes (\nabla s_k)\qquad \forall \; s_i \in \Gamma(L)
\end{equation}
when $k > 0$, and by the dual connection \cite[Problem 7-4]{LeeCM} when $k < 0$. Thus, a single HLBC gives rise to an entire parametrized family $(L^{\otimes k}, h_k , \nabla_k)$ of HLBCs over the same base manifold.
We have the following, proven in \cite[Section 1.2]{Morin20}.

\begin{propn}
	The triple $(L^{\otimes k}, h_k, \nabla_k) \to M$ is an HLBC whose curvature is given by
	\begin{equation}
		F(\nabla_k) = k  F(\nabla).
	\end{equation}
\end{propn}

This Proposition gives a geometric way to increase the magnetic field strength, which allows one to study the asymptotic limit of large magnetic fields, as is done in \cite{Morin20} and references therein.
In the sequel, we encode the entire family $(L^{\otimes k}, h_k , \nabla_k)$ in a single principal fiber bundle $Q = \operatorname{UF}(L,h)$, which can carry the structure of a sub-Riemannian manifold. It is the natural generalization of the space $U \times \bbS^1$ we considered previously.

\subsection{From magnetic fields to sub-Riemannian geometry}\label{sec:curvU1}

Magnetic fields can also be described in terms of principal bundles.
Indeed, given a principal $U(1)$-bundle $Q \to M$ with principal connection $\alpha\in \Omega^1(Q)$, one can construct an associated HLBC $(L,h,\nabla) \to M$ by taking the associated bundle $L = Q \times_{U(1)} \bbC$ (see \cite[V \S 2.5.6]{GreubV2}) and, similarly, given an HLBC $(L,h,\nabla) \to M$ the principal $U(1)$-bundle of unitary frames
\[
	Q = \operatorname{UF}(L,h) = \{ p \in L : |p|_h = 1 \} \xpi M
\]
carries a canonical principal connection $\alpha$ inducing $\nabla$.
(see e.g.\ \cite[VIII \S 7]{GreubV2}).
In particular, Definition~\ref{def:magnetic-field} is equivalent to the following.

\begin{defn}
	A \emph{magnetic field} on $M$ is a closed 2-form $B \in \Omega^2(M)$ such that there exists a principal $U(1)$-bundle $Q \to M$ with connection $\alpha$ satisfying $d\alpha = \pi\s B$.
\end{defn}

\begin{ex}
	[Trivial principal bundle]
	Consider the trivial line bundle $L = M \times \bbC$ of Example~\ref{ex:trivial-line-bundle}.
	Then, $Q=\operatorname{UF}(L,h) = M \times \bbS^1$ is the trivial principal $U(1)$-bundle over $M$.
	We saw that any connection on $L$ compatible with the Hermitian metric has the form $\nabla^A = d - iA$ for some real 1-form $A \in \Omega^1(M)$.
	It follows that the associated principal connection on $Q$ is given by
	\begin{equation}
		\alpha = dz + \pi\s A,
	\end{equation}
	where $z$ is the coordinate on $\bbS^1$ and $\pi\s A$ is the pullback of $A$ to $Q$. The curvature of this connection is then
	\begin{equation}
		d\alpha = \pi\s dA.
	\end{equation}
	The associated magnetic field is hence $B = dA$.
\end{ex}

\begin{ex}[Hopf fibration]\label{ex:hopf}
	Consider the sphere $\bbS^3 = \{ z = (z_0,z_1) \in \bbC^2 : |z_0|^2 + |z_1|^2 = 1 \}$ with the $U(1)$-action $z \mapsto e^{i\theta} z$, $\theta \in (-\pi,\pi]$.
	The quotient map
	\begin{equation}
		\pi : \bbS^3 \to \bbS^3 / U(1) \simeq \bbC P^1
	\end{equation}
	defines the \emph{Hopf fibration}, a non-trivial principal $U(1)$-bundle over $\bbC P^1 \simeq \bbS^2$.
	The 1-form
	\begin{equation}
	    \alpha = \frac{i}{2} \left( z_1 \, d\bar z_1 - \bar z_1 \, dz_1 + z_2 \, d\bar z_2 - \bar -z_2 \, dz_2 \right)
	\end{equation}
	is a principal connection on $\bbS^3$, and its curvature satisfies $d\alpha = \pi\s B$, where $B$ pulls back to $\tfrac{1}{2}\,\omega_{\bbS^2}$, with $\omega_{\bbS^2}$ being the round area form, under the identification of the base with the unit sphere.
	In particular
	\begin{equation}
		\frac{1}{2\pi} \oint_{\bbS^2} B = 1,
	\end{equation}
	and the associated line bundle $L = \bbS^3 \times_{U(1)} \bbC$ is the tautological bundle over $\bbS^2 \simeq \bbC P^1$. The corresponding HLBC corresponds to the Dirac monopole from Example~\ref{ex:magnetic-quantized} with $k=1$, and, more generally, the flux $k$ is obtained as the tensor power $L^{\otimes k}$.

	Note that $\alpha$ is the standard contact form on $\bbS^3$, so the sub-Riemannian structure defined below defines a sub-Riemannian sphere. We will see later in Section~\ref{sec:hopf} that this example generalizes to the complex Hopf fibrations $\bbS^{2d+1} \to \bbC P^d$.
\end{ex}

Given a principal connection $\alpha$ on a principal $U(1)$-bundle $Q \to M$, we can define a (possibly non-bracket-generating) sub-Riemannian structure on $Q$ by letting $\cD = \ker \alpha$ be the horizontal distribution, endowed with the pullback of the metric on $M$.
Observe also that $Q$ carries a canonically defined volume form: since $Q$ is a principal $U(1)$-bundle, we have the fundamental vector field $Z = \underline{1}$, where $1 \in \bbR \simeq \mathfrak{u}(1)$ is the generator of the Lie algebra $\mathfrak{u}(1)$.\footnote{Recall that for $x \in \fg$, the vector field $\underline{x}$ denotes the fundamental vector field on a principal $G$-bundle associated to $x$, see e.g.\ \cite[Chapter II]{GreubV2}.}
Declaring $Z$ to be unitary and orthogonal to the horizontal distribution $\cD$ gives a Riemannian metric $g_Q$ on $Q$, and thus a volume form $\mu$.
These ingredients allow to define the sub-Laplacian associated with $B$ as the sub-Laplacian of the sub-Riemannian structure $(Q,\cD,g_Q)$ with respect to the volume form $\mu$.
Since we are assuming the manifold $M$ to be closed, it follows that the sub-Laplacian is essentially self-adjoint and has discrete spectrum
\[
	0 = \lambda_1(Q) \le \lambda_2(Q) \le \cdots \rightarrow +\infty.
\]

\begin{rmk}
	It can be shown that this sub-Laplacian is equal to $-D\s D$, where $D$ is the exterior covariant derivative on the principal bundle (see e.g.\ \cite[Chapter II]{GreubV2}). Here, $D\s$ denotes the formal adjoint w.r.t.~ the volume form $\mu$ of the map
	\begin{equation}
		D: C^\infty(Q) \to \Omega^1(Q).
	\end{equation}
\end{rmk}

\begin{rmk}\label{rmk:contact-geom}
	If $M$ is even-dimensional and $B$ is non-vanishing, it defines a symplectic form on $M$. In this case, the above construction has a nice interpretation in terms of contact geometry.
	Indeed, by Theorem~\ref{thm:existence-uniqueness}, we have that $B/2\pi$ is integral and thus the Boothby-Wang Theorem \cite[Section~7.2]{geigesIntroduction2008} guarantees the existence of a principal $U(1)$-bundle $Q\xpi M$ and of a contact form $\alpha\in \Omega^1(Q)$ (i.e., such that $\alpha \wedge d\alpha\neq 0$) with $d\alpha = \pi\s B$.
	Moreover, the vector field $R$ defining the principal action of $U(1)$ on $Q$ is the Reeb vector field of $\alpha$, i.e., the unique vector field such that $\alpha(R) = 1$ and $d\alpha(R,\cdot) = 0$.
	In particular, $R$ coincides with the fundamental vector field of the principal $U(1)$-action.
\end{rmk}

\subsection{Fourier decomposition and eigenvalue bounds}\label{sec:fourier}

To generalize the Fourier decomposition of Section~\ref{sec:magn-ex}, we exploit some insights from operator theory on principal bundles. We refer, e.g., to \cite{SemiclassPpal}.
Let $Z$ be the fundamental vector field from before. One checks that its spectrum is $\sigma(Z) = \{ -ik : k \in \bbZ \}$.
This allows to decompose $C^\infty(Q)$ into eigenspaces of $Z$ as
\begin{equation}
	C^\infty(Q) = \bigoplus_{k \in \bbZ} C^\infty(Q)_k, \qquad
	C^\infty(Q)_k := \{ u_k \in C^\infty(Q) : Z u_k = -ik u_k \}.
\end{equation}
To better understand the above decomposition, we can interpret the eigenspaces of $Z$ in terms of the representation theory of $U(1)$.
Indeed, the irreducible representations $\varrho_k$ of $U(1)$  are
\begin{equation}
	\varrho_k : U(1) \to U(1), \qquad \varrho_k(z) = z^k, \qquad k \in \bbZ.
\end{equation}
It turns out that the condition $Zu_k= -ik u_k$ is equivalent to $u_k(q.z) = \varrho_k(z) u_k(q)$ for all $q \in Q$ and $z \in U(1)$, where $q.z$ denotes the principal action of $z$ on $q$.
It follows that the space $C^\infty(Q)_k$ can be identified with the space of sections $\Gamma(L^k)$ of the associated vector bundle $L^k = Q \times_{\varrho_k} \bbC$  \cite[Section 2.2.2]{SemiclassPpal}, thus allowing for the following decomposition of $C^\infty(Q)$:
\begin{equation}
	u\in C^\infty(Q) \quad \mapsto \quad (u_k)_{k\in\bbZ} \in \bigoplus_{k\in\bbZ} \Gamma(L^k).
\end{equation}

The vector field $Z$ is a Killing vector field for the metric $g_Q$ and thus it commutes with the sub-Laplacian $\Delta$. It follows that $\Delta$ preserves the eigenspaces of $Z$, and hence that the Fourier decomposition of $C^\infty(Q)$ is a decomposition into invariant subspaces for $\Delta$.
Specifically, we have (see \cite[Lemma 2.2.10]{SemiclassPpal})
\begin{equation}
	\Delta = \bigoplus_{k \in \bbZ} \Delta_k, \qquad \Delta_k:= -\nabla_k\s\nabla_k : C^\infty(Q)_k \to C^\infty(Q)_k.
\end{equation}
It follows that the sub-Laplacian acts on the $k$\textsuperscript{th} fiber as the magnetic Laplacian corresponding to $\nabla_k$ defined in equation \eqref{eq:nabla-k}.

\begin{rmk}\label{rmk:magneticlocal}
	On a local trivialization $U \subseteq M$, the operator $\Delta_k$ can be written as
	\begin{equation}
		-\Delta_k = (d - ikA)\s (d - ikA).
	\end{equation}
	This result can be found in \cite[Section 1.2.2]{SemiclassPpal}, and it shows that the bundle formulation of magnetic fields agrees, in coordinates, with the magnetic Laplacian as seen e.g.~in Section \ref{sec:magn-ex}.
\end{rmk}

At this point,  we can apply the material from the previous section to show that the sub-Laplacian splits along fibers. This leads to the following generalization of Theorem~\ref{thm:magnetic-lower-bound-simple-case}.

\begin{thm}\label{thm:magnetic-main-result}
	Let $Q \to (M,g)$ be a real-analytic principal $U(1)$-bundle over an oriented closed real-analytic Riemannian manifold with a real-analytic principal connection $A \in \Omega^1(Q;\bbR)$. Assume that the sub-Riemannian structure given by
	\begin{equation}
		\cD_q = \ker (A_q), \qquad q \in Q
	\end{equation}
	is bracket-generating. Let $L = Q \times_{\varrho_1} \bbC$ be the complex line bundle associated to $Q$ via the standard representation. Then, we have
	\begin{equation}\label{eq:magnetic-main-result}
		\lambda_1(M; \nabla_1) \geq \lambda_2(Q) \geq \frac{1}{4} h(Q)^2,
		\qquad\text{where}\qquad
		h(Q) := \inf \frac{\sigma(\partial S)}{\mu(S)},
	\end{equation}
	and the infimum is taken over all open subsets $S \subseteq Q$ with piecewise smooth boundary and $\mu(S) \leq \frac12 \mu(Q)$.
\end{thm}

\begin{proof}
	The second inequality in \eqref{eq:magnetic-main-result} follows from the Neumann-Cheeger inequality (Theorem~\ref{thm:neumann-cheeger}): the structure is bracket-generating by assumption, and all the data is real-analytic, so condition~\textbf{(C)} is satisfied.
	The simplification in the expression of the Cheeger constant $h(Q)$ is due to the fact that $Q$ is closed, see \cite{franceschi2022cheeger}.
	For the first inequality, the decomposition of the sub-Laplacian into its Fourier modes implies that the overall spectrum is $\sigma(-\Delta) = \bigcup_{k\in\bbZ} \sigma(\nabla_k\s\nabla_k)$. The zero mode contributes the spectrum of the standard Laplacian on $M$, including $0$, its first eigenvalue. The first non-zero eigenvalue of $Q$ is therefore exactly $\lambda_2(Q) = \min \big\{ \lambda_2(M), \inf_{k \neq 0} \lambda_1(M; \nabla_k) \big\}$. In particular, it follows that $\lambda_1(M; \nabla_1) \geq \lambda_2(Q)$, completing the proof.
\end{proof}

\begin{rmk}\label{rmk:ev-order}
	Clearly, this result is most effective when the magnetic modes are the ones setting the first spectral gap of $Q$.
	When this is determined by the $k = 0$ mode, the bound $\lambda_1(M; \nabla_1) \geq \lambda_2(Q)$ reduces to $\lambda_1(M; \nabla_1) \geq \lambda_2(M)$, which is independent of the magnetic field.
	We will see an instance of this for some of the Heisenberg Tori in Section~\ref{sec:heisenberg-tori}.

	Furthermore, in the Riemannian setting, Buser's inequality~\cite{Buser_1982},
	\begin{equation}\label{eq:buser}
		\lambda_2 \leq \widetilde{C}(\operatorname{Ric}_{\min}\, h + h^2),
	\end{equation}
	shows that the Cheeger constant and the spectral gap are comparable when $h$ is large. There is nonetheless an unavoidable loss of sharpness due to the squaring of $h$ in $\lambda_2 \geq \tfrac{1}{4}h^2$. Whether a sub-Riemannian analogue of Buser's inequality holds is an open question, and an answer would show whether the loss of precision observed in our explicit examples is intrinsic to the geometric constant or an artifact of the square.
\end{rmk}

To apply Theorem \ref{thm:magnetic-main-result} in practice, we need to bound the Cheeger constant $h(Q)$ from below. This is difficult in general, but isoperimetric inequalities provide one tool.
When the sub-Riemannian structure on $Q$ has constant rank, an inequality of this type follows from the sub-Riemannian generalization of the Santal\'o formula (see \cite{prandi2019sub}). Namely, we have that
\begin{equation}\label{eq:isoper}
	\frac{\sigma(\partial S)}{\mu(S)} \geq \frac{C}{\diam^r(S)}, \qquad C := 2\pi \theta^\vis \frac{|\mathbb{S}^{\kappa-1}|}{|\mathbb{S}^{\kappa}|},
\end{equation}
where $\kappa$ denotes the rank of the sub-Riemannian distribution and $\theta^\vis$, the visibility angle, is a positive geometric constant that depends on the geodesic flow on the manifold. We will not say more, since the latter will be just $1$ for the examples we study in the next sections.
Finally, the quantity $\diam^r(S)$ denotes the reduced diameter of the subset $S$, that is the maximum distance that can be traveled in the set $S$ along a sub-class of {reduced geodesics}. In particular, $\diam^r(S) \leq \diam^r(Q)$.
In the next sections, we see two examples where this can be applied to get rather explicit bounds.

\subsection{Comparison via the Bochner--Kodaira identity}\label{sec:algebraic}

The Cheeger inequality approach introduced above provides lower bounds on the first magnetic eigenvalue using Cheeger and isoperimetric-type inequalities on the total space $Q$. When the curvature of the connection is non-degenerate, one can also approach the problem directly via the creation-annihilation factorization of the magnetic Laplacian. This yields a lower bound in terms of the curvature that bypasses the Cheeger constant, and it will serve as a point of comparison for the approach of this paper. Since both bounds are explicit in the examples of the next section, the comparison also indicates where future work is most likely to be fruitful.

For simplicity, we will focus on Laplace-Beltrami operators on surfaces. It is well known~\cite{GriffithsHarris} that every closed oriented Riemannian surface $(M, g)$ is naturally a K\"ahler manifold: the metric and orientation determine a complex structure $J$ and a K\"ahler form $\omega_g$, namely the Riemannian volume. Given an HLBC $(L, h, \nabla) \to M$ with magnetic field $B = i F(\nabla)$, see Section~\ref{sec:b-field-mfd}, we can write $B = f \omega_g$ for a unique smooth function $f : M \to \bbR$, the magnetic field strength. The estimates below are well known, see for instance~\cite[Theorem~3 and \S 10]{Montgomery1995}. We include the main derivations for clarity and to adapt them to our notation, keeping the discussion brief and referring to~\cite{GriffithsHarris} for the relevant theory.

\begin{thm}\label{thm:algebraic-surface}
	Let $(M, g)$ be a closed oriented Riemannian surface with an HLBC $(L, h, \nabla)$ and magnetic field $B = f\omega_g$. If $f$ has definite sign, then for all $k \neq 0$:
	\begin{equation}\label{eq:algebraic-bound}
		\lambda_1(\nabla_k\s \nabla_k) \geq |k| \inf_M |f|.
	\end{equation}
\end{thm}

\begin{proof}
	The K\"ahler structure on $(M, g)$ induces a splitting $\nabla_k = \partial_{L^k} + \bar{\partial}_{L^k}$ into parts of type $(1,0)$ (holomorphic) and $(0,1)$ (antiholomorphic). On sections of~$L^k$, the cross-terms $\partial_{L^k}\s \bar{\partial}_{L^k}$ and $\bar{\partial}_{L^k}\s \partial_{L^k}$ vanish, since otherwise they would map to a negative type, giving the well-known expression
	\begin{equation}\label{eq:kA-laplacian-kaler}
		\nabla_k\s \nabla_k = \partial_{L^k}\s \partial_{L^k} + \bar{\partial}_{L^k}\s \bar{\partial}_{L^k}.
	\end{equation}

	On sections of~$L^k$ one has
	\begin{equation}\label{eq:kahler-identity}
		\bar{\partial}_{L^k}\s \bar{\partial}_{L^k} = \partial_{L^k}\s \partial_{L^k} - i\Lambda F(\nabla_k),
	\end{equation}
	where $\Lambda$ denotes the adjoint of the Lefschetz operator $\cL = \omega_g \wedge {-}$, and $i\Lambda F(\nabla_k)$ acts on sections by multiplication. This is the Bochner--Kodaira--Nakano identity on~$0$-forms~\cite[Theorem 1.4.12]{MaMarinescu}.
    We include a derivation for the reader's convenience.

	For a Hermitian holomorphic line bundle~\cite[Ch. 0 \S7]{GriffithsHarris}
	\begin{equation}\label{eq:twisted-kahler}
		\partial_{L^k}\s = i[\Lambda, \bar{\partial}_{L^k}], \qquad \bar{\partial}_{L^k}\s = -i[\Lambda, \partial_{L^k}].
	\end{equation}
	On sections $s \in \Gamma(L^k)$, for degree reasons similar to the ones above, $\Lambda s = 0$ and $\Lambda \partial_{L^k} s = \Lambda \bar{\partial}_{L^k} s = 0$. Using the first identity in \eqref{eq:twisted-kahler}:
	\[
		\partial_{L^k}\s \partial_{L^k} s = i \Lambda \bar{\partial}_{L^k} \partial_{L^k} s.
	\]
	Since $\bar{\partial}_{L^k}\partial_{L^k} + \partial_{L^k}\bar{\partial}_{L^k} = F(\nabla_k)$, this becomes
	\[
		\partial_{L^k}\s \partial_{L^k} s = i\Lambda F(\nabla_k) \cdot s \;-\; i\Lambda \partial_{L^k}\bar{\partial}_{L^k} s.
	\]
	For the second term, the second identity in \eqref{eq:twisted-kahler} gives %
	\[
		\Lambda \partial_{L^k}\bar{\partial}_{L^k} s = i \bar{\partial}_{L^k}\s \bar{\partial}_{L^k} s + \partial_{L^k}\underbrace{\Lambda\bar{\partial}_{L^k} s}_{=\,0} = i \bar{\partial}_{L^k}\s \bar{\partial}_{L^k} s.
	\]
	Therefore $\partial_{L^k}\s \partial_{L^k} = \bar{\partial}_{L^k}\s \bar{\partial}_{L^k} + i\Lambda F(\nabla_k)$ on sections, which is exactly equation \eqref{eq:kahler-identity}.

	Substituting \eqref{eq:kahler-identity} into \eqref{eq:kA-laplacian-kaler}, we obtain
	\begin{align}
		\nabla_k\s \nabla_k & = 2 \bar{\partial}_{L^k}\s \bar{\partial}_{L^k} + i\Lambda F(\nabla_k), \label{eq:weitzenbock-dbar} \\
		\nabla_k\s \nabla_k & = 2 \partial_{L^k}\s \partial_{L^k} - i\Lambda F(\nabla_k). \label{eq:weitzenbock-partial}
	\end{align}
	The curvature of the $k$\textsuperscript{th} tensor power is $F(\nabla_k) = k F(\nabla) = -ikB = -ikf\omega_g$, so
	\begin{equation}
		i\Lambda F(\nabla_k) = -i^2 kf \Lambda \omega_g = kf,
	\end{equation}
	since $\Lambda \omega_g = 1$ on a surface. Therefore equations \eqref{eq:weitzenbock-dbar} and \eqref{eq:weitzenbock-partial} become
	\begin{align}
		\nabla_k\s \nabla_k & = 2 \bar{\partial}_{L^k}\s \bar{\partial}_{L^k} + kf, \label{eq:dbar-factor} \\
		\nabla_k\s \nabla_k & = 2 \partial_{L^k}\s \partial_{L^k} - kf. \label{eq:partial-factor}
	\end{align}
	Suppose $f > 0$. For $k > 0$, equation \eqref{eq:dbar-factor} together with $\bar{\partial}_{L^k}\s \bar{\partial}_{L^k} \geq 0$ gives $\nabla_k\s \nabla_k \geq k \inf_M f$. For $k < 0$, equation \eqref{eq:partial-factor} together with $\partial_{L^k}\s \partial_{L^k} \geq 0$ gives $\nabla_k\s \nabla_k \geq |k| \inf_M f$. The case $f < 0$ follows by swapping the roles of \eqref{eq:dbar-factor} and \eqref{eq:partial-factor}.
\end{proof}

\begin{rmk}[K\"ahler manifolds of higher dimension]\label{rmk:kahler-higher}
	The proof of Theorem~\ref{thm:algebraic-surface} extends to any closed K\"ahler manifold $(M, g, \omega)$ of complex dimension~$d$. The key identity \eqref{eq:weitzenbock-dbar} generalizes to
	\begin{equation}\label{eq:kahler-higher}
		\nabla_k\s \nabla_k = 2 \bar{\partial}_{L^k}\s \bar{\partial}_{L^k} + k \Lambda B,
	\end{equation}
	where $\Lambda B$ denotes the trace of the magnetic field with respect to the K\"ahler form. Identity~\eqref{eq:kahler-higher} is the K\"ahler case of~\cite[(3.12)]{Demailly1985} restricted to $0$-forms.
	If $\Lambda B > 0$ everywhere, then for $k > 0$:
	\begin{equation}
		\lambda_1(\nabla_k\s \nabla_k) \geq k \inf_M \Lambda B.
	\end{equation}
	Combined with the analogous factorization for $k < 0$, one obtains $\lambda_1(\nabla_k\s \nabla_k) \geq |k| \inf_M |\Lambda B|$ whenever $\Lambda B$ has definite sign.
\end{rmk}

\section{Three illustrative examples}\label{sec:ex}

To illustrate the strengths and limitations of the sub-Riemannian approach, we apply Theorem~\ref{thm:magnetic-main-result} to two families of spaces where the spectrum is known exactly, the Heisenberg tori and the complex Hopf fibration, and a family of deformed Heisenberg tori where the spectrum is generally not known.

\begin{table}[!ht]
	\centering
	\begin{tabular}{l c c c}
		\toprule
		Example ($k=1$)                 & Exact $\lambda_1$ & Cheeger bound                                            & Bound from Section~\ref{sec:algebraic} \\
		\midrule
		Heisenberg torus $M_\ell$       & $1$               & $\dfrac{\pi}{8(1 + \ell^2)}$                             & $1$                                    \\[10pt]
		Hopf fibration                  & $2d$              & $\dfrac{C^2}{4\pi^2}$ \big($=\frac{1}{4}$ for $d=1$\big) & $2d$                                   \\
		Deformed torus \eqref{eq:deformed-heisenberg:phi} & ?               & $\dfrac{1}{8\pi(25\ell^2 + 1024(1+\ell^{-1})^2)}$           & 0                                      \\
		\bottomrule
	\end{tabular}
	\caption{Comparison of lower bounds on $\lambda_1(\nabla_1\s\nabla_1)$ for the three examples below. For the deformed Heisenberg torus, the bound refers to the specific deformation \eqref{eq:deformed-heisenberg:phi}. The constant $C$ is the one appearing in the isoperimetric inequality \eqref{eq:isoper}.}
	\label{tab:comparison}
\end{table}

Table~\ref{tab:comparison} summarizes the bounds derived in the following subsections.

As the table shows, for the Heisenberg tori the algebraic bound is independent of $\ell$ and captures the exact magnetic eigenvalue, whereas the Cheeger bound decays as $\ell \to \infty$, matching the decay of $\lambda_2(M_\ell) = 2\pi/\ell^2$ that governs the spectral gap for $\ell \geq 3$ (see Remark~\ref{rmk:ev-order}). Our estimate is therefore not optimal here, but both the isoperimetric inequality and the Cheeger inequality contribute to the loss of precision; see the discussion around \eqref{eq:buser}.

In the case of the Hopf fibration, on the other hand, the Cheeger constant can be determined exactly. Despite that, the spectral bound \eqref{eq:hopf-spectral-bound} remains not sharp: the loss in this case is entirely due to the Cheeger inequality $\lambda_2 \geq \frac{1}{4} h^2$, not the isoperimetric step.

An open question is under which conditions the Cheeger approach can be improved to track the magnetic eigenvalue more closely, and in greater generality. One route is to incorporate the equivariant structure into the Cheeger problem, restricting the infimum in the definition of $h(Q)$ to action-invariant separating hypersurfaces, so as to obtain $k$-dependent lower bounds.
\medskip

This discussion may appear to disadvantage our method, but the examples under consideration are of a very special nature.
The direct algebraic estimates are precise in these factorizable cases, but they require the magnetic curvature to be non-degenerate and bounded away from zero and the base to be a K\"ahler manifold. This holds automatically for oriented surfaces and for $\bbC P^d$, but excludes many other examples.
Our approach, by contrast, makes no strong assumption on the underlying manifold and requires only that the vector potential define a bracket-generating distribution. The deformed Heisenberg torus in Table~\ref{tab:comparison} illustrates this contrast: the algebraic bound is trivial, but the Cheeger bound is positive. More generally, Proposition~\ref{prop:deformed-transport-cheeger} gives the magnetic lower bound $1/(4C^2)$ for any deformed Heisenberg torus satisfying the horizontal $L^1$ Poincar\'e inequality~\eqref{eq:deformed-poincare-hypothesis} with constant $C$. Lemma~\ref{lem:deformed-horizontal-transport} gives an explicit estimate for $C$ in terms of the deformation.
The technique leading to the estimate of the Cheeger constant does, however, also give a better explicit bound for the eigenvalue (see Remark~\ref{rmk:deformed-horizontal-transport-L2}), and we do not know of a specific example in which our Cheeger approach is simpler than a direct estimate.

\subsection{Heisenberg tori}\label{sec:heisenberg-tori}

In this section, we study a family of manifolds called Heisenberg tori. They belong to the category of nilmanifolds, because they arise as a quotient of a nilpotent Lie group (in this case the Heisenberg group) by a lattice. They are compact manifolds without boundary that carry the structure of a principal $U(1)$-bundle, which makes them a natural test case for Theorem \ref{thm:magnetic-main-result}. Moreover, the spectrum of the Heisenberg tori is known explicitly (see e.g.\ \cite{ColindeVerdire1984,ColindeVerdire2018}), so we can compare our estimates against the exact values.

Let $(G ,\star)$ be the Heisenberg group on $\bbR^3$ with non-Abelian group structure
\[
	(x,y,z) \star (x',y',z') = (x + x' , y + y', z + z'  - xy').
\]
The Lie algebra of left-invariant vector fields on $G$ is spanned by
\begin{equation}\label{eq:Heisenberg-basis}
	X = \pdv{x}, \qquad Y = \pdv{y} - x \pdv{z}, \qquad Z = \pdv{z}
\end{equation}
with commutation relations $[X,Y] = -Z$ and $[X,Z] = [Y,Z] = 0$. Moreover, there is a left-invariant volume form given by $\mu = dx \wedge dy \wedge dz$.

There is a family of discrete subgroups
\[
	\Gamma_\ell := \sqrt{2 \pi}\; \ell \; \bbZ_x \times \sqrt{2 \pi} \;  \bbZ_y \times 2 \pi \; \bbZ_z,
\]
labeled by an integer $\ell \in \bbN$. The {Heisenberg tori} are defined as the quotient space $M_\ell := \Gamma_\ell \setminus G$. Since $X,Y,Z$ and $\mu$ are left-invariant, these objects are well-defined on $M_\ell$.

We study the topological properties of the spaces $M_\ell$. Note that $M_\ell$ is not homeomorphic to a 3-torus, as the fundamental group $\pi_1(M_\ell) \simeq \Gamma_\ell$ is non-Abelian. Let $C := \{ (0,0,t) : t \in \bbR \}$ be the center of $G$. The quotient space $E = G/C$ is isomorphic to the additive group $ (\bbR^2,+)$ because there is a surjective group homomorphism
\begin{equation}\label{eq:heisenberg-phi}
	\ph : G \to \bbR^2 : \ph(x,y,z) = (x,y).
\end{equation}
Let $\tilde{\Gamma}_\ell$ be the quotient group $\Gamma_\ell/(\Gamma_\ell \cap C)$. Via the same homomorphism $\ph$, $\tilde{\Gamma}_\ell$ is isomorphic to the lattice $ \sqrt{2 \pi}\; \ell \; \bbZ_x \times \sqrt{2 \pi} \; \bbZ_y \subseteq \bbR^2_{(x,y)}$. We conclude that the quotient $E/\tilde{\Gamma}_\ell$ is isomorphic to a rectangular torus $\bbT^2_\ell$.

\begin{thm}\label{thm:heisenberg-tori-bundle}
	There is a well-defined surjective map $M_\ell = \Gamma_\ell \setminus G \to \bbT^2_\ell$ giving $M_\ell$ the structure of a principal $U(1)$-bundle over $\bbT^2_\ell$. The 1-form $A = dz + xdy$ defines a principal connection on $M_\ell$.
\end{thm}

\begin{proof}
	Let $\ph$ be the map from equation \eqref{eq:heisenberg-phi} and let $\pi : \bbR^2 \to \bbT^2_\ell$ be the canonical projection. A simple calculation shows that $\pi \circ \ph$ descends to the quotient, so we have a well-defined surjective map $\tilde{\pi} : M_\ell \to \bbT^2_\ell$ given by
	\begin{equation}
		\tilde{\pi}([(x,y,z)]_\sim) = [(x,y)]_\sim, \qquad (x,y,z) \in G.
	\end{equation}
	Fibers of $\tilde{\pi}$ are circles.

	There is a well-defined right-action of the Abelian group $\bbR$ on $M_\ell$ given by
	\begin{equation}
		[(x,y,z)]_\sim . t = [(x,y,z+t)]_\sim, \qquad (x,y,z) \in G, \; t \in \bbR,
	\end{equation}
	which is $2\pi$-periodic in $t$. We thus get a free and fiber-preserving action of $U(1)$ on $M_\ell$. The local trivializations are obtained by taking for the $U_\alpha \subseteq \bbT^2_\ell$ different fundamental domains, such as $(0 , \sqrt{2 \pi} \; \ell)_x \times (0,\sqrt{2 \pi})_y$. Thus, $M_\ell \xrightarrow{\tilde{\pi}} \bbT^2_\ell$ has the structure of a principal $U(1)$-bundle.

	Finally, the 1-form $A$ given in the theorem is left-invariant, hence it defines a 1-form on $M_\ell$. Moreover, the vector fields associated to the $U(1)$-action are preserved by the connection form $A$, because they are in the direction $\pdv{z}$. It remains to check equivariance of $A$. Since the group $U(1)$ is Abelian, this comes down to checking that
	\begin{equation}
		R_t\s A = A,
	\end{equation}
	where $R_t$ denotes the action of $t \in U(1)$ on $M_\ell$. But since this is just a translation $z \mapsto z + t$, the form $A$ is clearly preserved, completing the proof.
\end{proof}

\begin{rmk}\label{rmk:heisenberg-tori-magnetic-field}
	The magnetic field associated to $A$ is given by the curvature of the principal connection, which can be computed as
	\begin{equation}
		B = dA + \frac{1}{2} [A,A] = dA = dx \wedge dy,
	\end{equation}
	where the commutator term vanishes because $U(1)$ is Abelian. This form descends to a 2-form on the base space $\bbT^2_\ell$ given by the same formula $B = dx \wedge dy$. Hence, the connection $A$ induces a constant magnetic field on $\bbT^2_\ell$. The total flux is quantized:
	\begin{equation}
		\oint_{\bbT^2_\ell} B = \oint_{\bbT^2_\ell} dx \wedge dy = \sqrt{2 \pi} \ell \cdot \sqrt{2 \pi} = 2 \pi \ell \in 2 \pi \bbZ,
	\end{equation}
	as we remarked in Example \ref{ex:magnetic-quantized}.
\end{rmk}

\subsubsection{Sub-Laplacian and spectrum}

We have just seen that $M_\ell \to \bbT^2_\ell$ is a principal bundle with connection.
So, as described in Section \ref{sec:b-field-mfd}, we obtain a distribution on $M_\ell$ where the horizontal subspaces are given by
\begin{equation}
	\cD_q = \ker(A_q), \qquad q \in M_\ell.
\end{equation}
This kernel is spanned by the vector fields $X$ and $Y$, and their bracket is given by $[X,Y] = -Z$, so this distribution is bracket-generating. The space $M_\ell$ is a sub-Riemannian manifold with $X$ and $Y$ being an orthonormal frame for the sub-Riemannian metric. It also carries a canonical volume form $\mu = dx \wedge dy \wedge dz$, so we have all the necessary ingredients to study the sub-Laplacian.

\begin{propn}
	The geometric sub-Laplacian on $M_\ell$ is given by
	\begin{equation}
		\Delta u = \di_\mu (\nabla_H u) = (X^2 + Y^2 )u.
	\end{equation}
\end{propn}

\begin{proof}
	Immediate since $X$ and $Y$ are divergence-free.
\end{proof}

It happens that the spectrum of $\Delta$ can be computed exactly, see for example \cite{ColindeVerdire1984,ColindeVerdire2018}.

\begin{thm}
	The spectrum of the sub-Laplacian is given by
	\begin{equation}\label{eq:spectrum-heisenberg-flat}
		\sigma(- \Delta) = \{ (2n+1) |k| : k \in \bbZ \setminus \{0\}, \; n \in \bbN \} \cup \left\{ 2 \pi \left( n^2 + \frac{m^2}{\ell^2} \right) : n,m \in \bbZ \right\}.
	\end{equation}
\end{thm}

\begin{proof}[Sketch of the proof]
	As discussed in Section \ref{sec:b-field-mfd}, a Fourier decomposition can be used to split the sub-Laplacian into magnetic Laplacians $\Delta = \bigoplus_{k \in \bbZ} \Delta_k$. Accordingly, the spectrum is a union $\sigma(- \Delta) = \bigcup_{k \in \bbZ} \sigma(-\Delta_k)$.
	Recalling that $-\Delta_0$ is just the usual Laplacian operator on the rectangular torus $\bbT^2_\ell$ (with side lengths $\sqrt{2\pi}\ell$ and $\sqrt{2\pi}$), its spectrum is given by
	\begin{equation}
		\sigma(- \Delta_0) =  \left\{ 2 \pi \left( n^2 + \frac{m^2}{\ell^2} \right) : n,m \in \bbZ \right\}.
	\end{equation}
	The other part of the union comes from the magnetic Laplacians with nonzero $k$. To see this, we can use a method similar to the one that is used to find the spectrum of the (quantum) harmonic oscillator. Indeed, let $a = X + iY$, whose formal adjoint is $a\s = -X + iY$ since $X$ and $Y$ are divergence-free. Using the commutator $[X,Y] = -Z$, we compute
	\begin{align}
		a a\s & = -(X^2+Y^2) + i[X,Y] = -\Delta - iZ, \\
		a\s a & = -(X^2+Y^2) - i[X,Y] = -\Delta + iZ.
	\end{align}
	This gives $[a, a\s] = -2i Z$ and $-\Delta = a\s a - iZ$. If we restrict these identities to a single Fourier mode where $Z$ acts as multiplication by $-ik$, we get
	\begin{align}
		[a_k , a_k\s] & = -2k,           \\
		-\Delta_k     & = a_k\s a_k - k.
	\end{align}
	If $k < 0$, $[a_k, a_k\s] = -2k > 0$. By the lemma below, the non-negative operator $B = a_k\s a_k$ has spectrum $\{-2nk : n \in \bbN\}$. Thus, the spectrum of $-\Delta_k = B - k$ is exactly $\{ -(2n+1)k : n \in \bbN \}$, which is $\{(2n+1)|k|\}$. A symmetric argument using $[a_k\s, a_k] = 2k > 0$ and $-\Delta_k = a_k a_k\s + k$ applies for $k > 0$, giving $(2n+1)|k|$ overall.
\end{proof}

\begin{lem}
	Let $a$ be a closed operator on a Hilbert space. We assume that the self-adjoint operator $B= a\s a$ has a compact resolvent and that $[a, a\s] = cI$, with $c \neq 0$. Then, the spectrum of $B$ consists of the eigenvalues $\{ n|c| : n \in \bbN \}$.
\end{lem}

\begin{proof}
	See \cite[Lemma 3.1]{ColindeVerdire2018}.
\end{proof}

\begin{rmk}\label{rmk:flat-surface}
	Note that the creation-annihilation approach above is practically the same as the one used for Theorem~\ref{thm:algebraic-surface}, assuming the base surface to be flat.

	Let $\{E_1, E_2\}$ be a divergence-free orthonormal frame with $[E_1, E_2] = 0$. Using the notation of Section~\ref{sec:b-field-mfd}, let $(\nabla_k)_{E_j}$ denote the covariant derivative along the vector field $E_j$ induced by the connection $\nabla_k$. In a local trivialization where $\nabla_k = d - ikA$, this operator acts on sections simply as $E_j - ikA(E_j)$.

	Define the creation and annihilation operators
	\[
		a_k = (\nabla_k)_{E_1} + i (\nabla_k)_{E_2}, \qquad a_k\s = -(\nabla_k)_{E_1} + i (\nabla_k)_{E_2}.
	\]
	Then by direct computation, $[(\nabla_k)_{E_1}, (\nabla_k)_{E_2}] = -ikf$, and we get
	\begin{equation}\label{eq:flat-factorization}
		\nabla_k\s \nabla_k = -(\nabla_k)_{E_1}^2 - (\nabla_k)_{E_2}^2 = a_k\s a_k + kf = a_k a_k\s - kf,
	\end{equation}
	which recovers \eqref{eq:dbar-factor} and \eqref{eq:partial-factor} since $a_k\s a_k = 2\bar{\partial}_{L^k}\s \bar{\partial}_{L^k}$ and $a_k a_k\s = 2\partial_{L^k}\s \partial_{L^k}$.
\end{rmk}

\subsubsection{Low-lying magnetic spectrum of the Heisenberg tori}

We now apply the method from Section \ref{sec:b-field-mfd} to the Heisenberg tori. First of all, because of the fiber decomposition of the sub-Laplacian, we have the bound
\begin{equation}\label{eq:fiber-bound-heisenberg}
	\lambda_1(\bbT^2_\ell ; \nabla_1) \geq \lambda_2(M_\ell),
\end{equation}
where $\lambda_1(\bbT^2_\ell ; \nabla_1)$ denotes the first magnetic eigenvalue on the torus induced by the connection $\nabla_1$, and $\lambda_2(M_\ell)$ denotes the first nontrivial eigenvalue of the sub-Laplacian on $M_\ell$. Using the Cheeger inequality, we have the lower bound
\begin{equation}\label{eq:estimate-fourier-decomp}
	\lambda_2(M_\ell) \geq \frac{1}{4} h(M_\ell)^2.
\end{equation}
We now derive a lower bound on the Cheeger constant from the geometry of the manifold $M_\ell$.
As noted in Section \ref{sec:b-field-mfd}, since $M_\ell$ has no boundary, unlike $Q = U \times \bbS^1$ from the previous example, we can bound the Cheeger constant by applying the isoperimetric-type inequality \eqref{eq:isoper} to subsets comprising less than half the total volume.
Indeed, in a closed manifold, instead of any (possibly disconnected) hypersurface that cuts the manifold into two parts, we may directly work with the smallest of the two parts.

Conveniently, the reduced geodesics of Heisenberg tori can be computed exactly, and this is done in the paper \cite{prandi2019sub}. They are precisely lifts of straight lines in (a fundamental domain of) the torus $\bbT^2_\ell$, with their length being equal to the Euclidean length of the line segment in the plane. From this, we conclude that the maximal length of a reduced geodesic is a diagonal of the fundamental rectangle, i.e.
\begin{equation}
	\diam^r(M_\ell) \leq \sqrt{2 \pi + 2 \pi \ell^2}.
\end{equation}
So we conclude
\begin{equation}
	\lambda_2(M_\ell) \geq \frac{1}{4} h(M_\ell)^2 \geq \frac{1}{4} \frac{C^2}{2 \pi(1 + \ell^2)}.
\end{equation}
By tracking the constants in \eqref{eq:isoper}, we find that $C = \pi$, so we have the final lower bound
\begin{equation}\label{eq:heisenberg-spectrum-result}
	\lambda_2(M_\ell) \geq \frac{\pi}{8(1 + \ell^2)}.
\end{equation}

Now, we compare the bound \eqref{eq:heisenberg-spectrum-result} to the exactly known values of the spectrum $\sigma (\nabla_k \s \nabla_k)$ on $\bbT^2_\ell$. From equation \eqref{eq:spectrum-heisenberg-flat}, we see the exact spectrum of the sub-Laplacian on $M_\ell$, which decomposes into the Neumann spectrum of $\bbT^2_\ell$
\begin{equation}
	\left\{ 2 \pi \left( n^2 + \frac{m^2}{\ell^2} \right) : n,m \in \bbZ \right\}
\end{equation}
and the spectrum of $\nabla_k\s \nabla_k$
\begin{equation}
	\left\{ (2n+1) |k| : n \in \bbN \right\}.
\end{equation}
The estimate \eqref{eq:estimate-fourier-decomp} is best when the first magnetic eigenvalue coincides with $\lambda_2(M_\ell)$.
Note that $\lambda_1(\nabla_k\s\nabla_k) = |k|$ for all $k \neq 0$ and thus, independently of $\ell$,
\begin{equation}
	\inf_{k \neq 0} \lambda_1(\nabla_k \s \nabla_k) = \lambda_1(\nabla_{\pm 1}\s \nabla_{\pm 1}) = 1.
\end{equation}
At the same time, the first nonzero eigenvalue of $\Delta_0$ on $\bbT^2_\ell$ is
\begin{equation}
	\lambda_2(-\Delta_0) = \frac{2 \pi}{\ell^2},
\end{equation}
which is less than 1 whenever $\ell \geq 3$. %
In this case, the estimate \eqref{eq:fiber-bound-heisenberg} is an equality when $\ell \in \{1,2\}$, and ceases to be sharp for $\ell \geq 3$ where the second eigenvalue of the sub-Laplacian $\lambda_2(M_\ell) = 2\pi / \ell^2$ comes from the Laplacian on the torus rather than the magnetic spectrum.

In summary, the estimate \eqref{eq:heisenberg-spectrum-result} reads
\begin{equation}
	\frac{2 \pi}{\ell^2} \geq \frac{\pi}{8 (1 + \ell^2)},
\end{equation}
and captures the correct decay of the spectrum in $\ell$.
\medskip

Contrast this with the algebraic approach from Section~\ref{sec:algebraic}. In this case, the magnetic field is $B = dx \wedge dy = \omega_g$, so $f = 1$. Theorem~\ref{thm:algebraic-surface} then gives
\begin{equation}
	\lambda_1(\nabla_k\s \nabla_k) \geq |k|.
\end{equation}
Since the exact first magnetic eigenvalue is $(2 \cdot 0 + 1)|k| = |k|$, the bound in this case is sharp, and compares to \eqref{eq:heisenberg-spectrum-result} as
\begin{equation}
	\lambda_1(\nabla_1\s \nabla_1) = 1 \geq \frac{\pi}{8(1 + \ell^2)}.
\end{equation}

\subsection{Complex Hopf fibration}\label{sec:hopf}

The complex Hopf fibration~\cite{BaudoinWang2013}, which for $d = 1$ reduces to the Hopf fibration of Example~\ref{ex:hopf}, provides another natural application of Theorem \ref{thm:magnetic-main-result}. Unlike for the Heisenberg tori, here the isoperimetric-type inequality \eqref{eq:isoper} is sharp~\cite{prandi2019sub}.

Consider the odd-dimensional sphere $\bbS^{2d+1} \subset \bbC^{d+1}$, equipped with the round metric. The $U(1)$-action
\begin{equation}
	z \mapsto e^{i\theta} z, \qquad z \in \bbS^{2d+1}, \; \theta \in (-\pi, \pi],
\end{equation}
defines the complex Hopf fibration
\begin{equation}
	\bbS^1 \hookrightarrow \bbS^{2d+1} \xrightarrow{p} \bbC P^d,
\end{equation}
which is a principal $U(1)$-bundle over the complex projective space $\bbC P^d$ equipped with the Fubini--Study metric~\cite[Example 12.2.22]{Nic}. The standard connection 1-form on $\bbS^{2d+1}$ is
\begin{equation}\label{eq:std-Kaeler}
	A = \frac{1}{2i} \sum_{j=0}^d \left(\bar{z}_j \, dz_j - z_j \, d\bar{z}_j\right)\bigg|_{\bbS^{2d+1}},
\end{equation}
and the horizontal distribution $\cD = \ker A$ has rank $2d$. The vertical direction is spanned by the unit vector field $\sum_{j=0}^d (x_j \partial_{y_j} - y_j \partial_{x_j})$, where $z_j = x_j + iy_j$. Since the curvature $dA|_{\cD}$ is non-degenerate on the horizontal distribution, at each point there exist horizontal vector fields $X, Y \in \Gamma(\cD)$ such that their bracket has a non-zero vertical component. Hence, $\cD + [\cD, \cD] = T\bbS^{2d+1}$, making the distribution bracket-generating. All the data is real-analytic, so the assumptions of Theorem \ref{thm:magnetic-main-result} are satisfied.

\subsubsection{Sub-Laplacian and spectrum}

The sub-Laplacian on $\bbS^{2d+1}$ is related to the Laplace--Beltrami operator by $\Delta_{\mathrm{sub}} = \Delta_{\bbS^{2d+1}} - \xi^2$ \cite{BaudoinWang2013}. The standard decomposition of $L^2(\bbS^{2d+1})$ into spaces $\cH_{p,q}$ of harmonic polynomials of bidegree $(p,q)$ in $(z, \bar{z})$ (see e.g.\ \cite[Section 12.2]{Rudin1980}) yields that on $\cH_{p,q}$:
\begin{itemize}
	\item the Laplace--Beltrami eigenvalue is $(p+q)(p+q+2d)$,
	\item the $U(1)$-action satisfies $\xi\big|_{\cH_{p,q}} = i(p-q) \, \id$.
\end{itemize}
Since $\xi^2$ acts as $-(p-q)^2$ on $\cH_{p,q}$, the eigenvalues of the positive sub-Laplacian $-\Delta_{\mathrm{sub}}$ are
\begin{equation}\label{eq:hopf-eigenvalue}
	(p+q)(p+q+2d) - (p-q)^2 = 4pq + 2d(p+q), \qquad p, q \in \bbN.
\end{equation}
\begin{rmk}
	In \cite{BaudoinWang2013}, the spectrum of the sub-Laplacian on $\bbS^{2n+1}$ is expressed in terms of Jacobi polynomials with eigenvalues $\lambda_{m,k} = 4m(m + |k| + n) + 2|k|n$, where $m \geq 0$ and $k \in \bbZ$. The parameterization $(p,q)$ used here is related by $m = \min(p,q)$, $|k| = |p - q|$, and $n = d$, so that $\lambda_{m,k} = 4pq + 2d(p+q)$.
\end{rmk}
As in Section \ref{sec:b-field-mfd}, the Fourier decomposition along the $U(1)$-fiber splits the sub-Laplacian into magnetic Laplacians $\nabla_k\s \nabla_k$ on $\bbC P^d$, labeled by $k = p - q \in \bbZ$. The eigenvalues on the $k$-th fiber are thus those of \eqref{eq:hopf-eigenvalue} with the constraint $p - q = k$:
\begin{equation}
	\sigma(\nabla_k\s \nabla_k) = \left\{ 4pq + 2d(p+q) : p - q = k, \; p, q \in \bbN \right\}.
\end{equation}
In particular, the first magnetic eigenvalue of each fiber is
\begin{equation}
	\lambda_1(\nabla_k\s \nabla_k) = 2d|k|,
\end{equation}
achieved at $(p,q) = (|k|, 0)$ for $k \geq 0$ (or $(0, |k|)$ for $k \leq 0$).
The $k = 0$ mode is the Fubini--Study Laplacian on $\bbC P^d$, with spectrum $\{4p(p+d) : p \in \bbN\}$ and first nontrivial eigenvalue $\lambda_2(\bbC P^d) = 4(d+1)$.

The complete spectrum of the sub-Laplacian on $\bbS^{2d+1}$ therefore decomposes as
\begin{equation}\label{eq:spectrum-hopf}
	\sigma(-\Delta_{\mathrm{sub}}) = \left\{ 4pq + 2d(p+q) : p, q \in \bbN \right\},
\end{equation}
with the first nontrivial eigenvalue
\begin{equation}
	\lambda_2(\bbS^{2d+1}) = \min\big(2d, \, 4(d+1)\big) = 2d,
\end{equation}
occurring on the $k = \pm 1$ modes (for all $d \geq 1$). Differently from the Heisenberg tori, in this example the first nontrivial eigenvalue of the sub-Laplacian is always dictated by the magnetic modes.

\subsubsection{Low-lying magnetic spectrum of the Hopf fibration}

When $\partial Q = \varnothing$, the Cheeger constant can be computed
\begin{equation}\label{eq:cheeger-closed}
	h(Q) :=  \inf_{S \subseteq Q, \mu(S) \leq \frac{1}{2} \mu(Q)} \frac{\sigma(\partial S)}{\mu(S)},
\end{equation}
where the infimum is taken over all open subsets $S \subseteq Q$ with piecewise smooth boundary which have less than half of the total volume, see Theorem~\ref{thm:magnetic-main-result} and \cite{franceschi2022cheeger}.
By Theorem \ref{thm:magnetic-main-result}, this observation implies that
\begin{equation}\label{eq:hopf-chain}
	\lambda_1(\bbC P^d; \nabla_1) \geq \lambda_2(\bbS^{2d+1}) \geq \frac{1}{4} h(\bbS^{2d+1})^2.
\end{equation}
From the spectral computation above, $\lambda_1(\bbC P^d; \nabla_1) = 2d = \lambda_2(\bbS^{2d+1})$, so the first inequality is sharp: the fiber decomposition bound is an equality.

To bound the Cheeger constant, we apply the isoperimetric inequality \eqref{eq:isoper}. As shown in \cite{prandi2019sub}, the reduced sub-Riemannian geodesics on $\bbS^{2d+1}$, with the sub-Riemannian structure induced by the Hopf fibration, are a subset of the Riemannian geodesics, i.e.\ great circle arcs. Since the longest minimizing great circle arc on $\bbS^{2d+1}$ has length $\pi$, we have
\begin{equation}
	\diam^r(\bbS^{2d+1}) = \pi.
\end{equation}
Tracking the constants in the isoperimetric inequality \eqref{eq:isoper}, since the rank is $2d$, we obtain the lower bound
\begin{equation}\label{eq:hopf-spectral-bound}
	\lambda_2(\bbS^{2d+1}) \geq \frac{1}{4} h(\bbS^{2d+1})^2 \geq \frac{C^2}{4\pi^2}.
\end{equation}

The interesting feature of this example is that the isoperimetric-type inequality \eqref{eq:isoper} is sharp for the Hopf fibration. Indeed, \cite[Propositions 3.8 and 3.10]{prandi2019sub} show that for the hemisphere $\bbS^{2d+1}_+$, all the inequalities in the derivation of \eqref{eq:isoper} become equalities: the visibility angle satisfies $\theta^\vis = 1$ and $\diam^r(\bbS^{2d+1}_+) = \pi$. Since the hemisphere is a candidate in the Cheeger infimum with $\mu(\bbS^{2d+1}_+) = \frac{1}{2} \mu(\bbS^{2d+1})$, this yields
\begin{equation}
	h(\bbS^{2d+1}) \leq \frac{\sigma(\partial \bbS^{2d+1}_+)}{\mu(\bbS^{2d+1}_+)} = \frac{C}{\pi},
\end{equation}
matching the lower bound from \eqref{eq:isoper}.

For the simplest case $d = 1$ (the Hopf fibration $\bbS^1 \hookrightarrow \bbS^3 \to \bbC P^1 \simeq \bbS^2$), the rank is $2$ and $C = \pi$, so $h(\bbS^3) = 1$ and
\begin{equation}
	\lambda_1(\bbC P^1; \nabla_1) = 2 \geq \frac{1}{4}.
\end{equation}
\medskip

We now proceed with the algebraic approach from Section~\ref{sec:algebraic}. On the Hopf fibration, denote by $\omega_{FS}$ the K\"ahler form of the Fubini--Study metric on $\bbC P^d$, normalized so that $p$ is a Riemannian submersion from the round sphere (see also \cite[Ch. 13.2-4]{Moroianu_2007}). The standard connection 1-form $A$ on $\bbS^{2d+1}$, see \eqref{eq:std-Kaeler}, has curvature $dA = p^* B$, yielding a magnetic field $B = 2\omega_{FS}$.
Since $\Lambda \omega_{FS} = d$, $B$ has K\"ahler trace $\Lambda B = 2\Lambda \omega_{FS} = 2d$. By Remark~\ref{rmk:kahler-higher}, we obtain
\begin{equation}
	\lambda_1(\nabla_1\s \nabla_1) \geq 1 \inf_M |\Lambda B| = 2d,
\end{equation}
which is precisely the first magnetic eigenvalue, see equation \eqref{eq:hopf-eigenvalue} with $q=0$.

\subsection{Deformed Heisenberg tori}\label{sec:deformed-heisenberg}

It remains to give an example where the magnetic field changes sign. Consider again the Heisenberg tori from Section~\ref{sec:heisenberg-tori}, but now deform the connection to
\begin{equation}
	A = dz + (x + \phi(x))\,dy,
\end{equation}
where $\phi : \bbR \to \bbR$ is real-analytic with period $L = \sqrt{2\pi}\ell$. By periodicity, $\phi(x)\,dy$ is a form on $\bbT^2_\ell$, so we are adding its pullback to the original connection on $M_\ell$.
To lighten the notation, let $f(x) = x + \phi(x)$. The magnetic field is now $B = f'(x)\,dx\wedge dy$. Since $f' = 1 + \phi'$ has mean $1$ over a period, the flux is still $2\pi\ell$, as in Remark~\ref{rmk:heisenberg-tori-magnetic-field}, but the field changes sign as soon as $\phi'$ takes values below $-1$.

For a concrete example, let
\begin{equation}\label{eq:deformed-heisenberg:phi}
	\phi(x)=\frac{L}{\pi}\sin\left(\frac{2\pi x}{L}\right).
\end{equation}
Then $B = (1 + 2\cos(2\pi x/L))\,dx\wedge dy$, so the sign assumption in Theorem~\ref{thm:algebraic-surface} fails. Let us see what we can get from Theorem~\ref{thm:magnetic-main-result} instead.

\subsubsection{Sub-Laplacian and low-lying spectrum}
As for the standard Heisenberg torus, we take $\cD = \ker A$ with orthonormal frame
\begin{equation}\label{eq:deformed-fields}
	X=\partial_x, \qquad Y=\partial_y-f(x)\partial_z.
\end{equation}
The metric $g = dx^2 + dy^2 + A^2$ has the same volume form $\mu = dx\wedge dy\wedge dz$ as before. Since $X$ and $Y$ are divergence-free, the sub-Laplacian is again $\Delta = X^2 + Y^2$. In example~\eqref{eq:deformed-heisenberg:phi}, separating variables in $y$ and $z$ no longer gives a harmonic oscillator as in the standard case, and we do not know the spectrum in closed form.

It remains to check that $\cD$ is bracket-generating, since $[X,Y] = -f'(x)\partial_z$ vanishes wherever the magnetic field does. In our example \eqref{eq:deformed-heisenberg:phi}, the zeros of $f'$ are simple, so the second bracket $[X,[X,Y]] = -f''(x)\partial_z$ does not vanish at these points. More generally, taking further brackets with $X$ gives the successive derivatives of $f'$. Since $f'$ is real-analytic and has mean $1$, it cannot vanish to infinite order. The distribution is therefore bracket-generating for every $\phi$ under consideration.

\subsubsection{Bounding the Cheeger constant}
To bound $h(M_\ell)$ we use the fact that the coefficients of $X$ and $Y$ depend only on $x$. At fixed $x$, following $Y$ amounts to a translation in the direction $(1,-f(x))$ in the $(y,z)$-plane. If we move along $X$ to a point where $f$ takes a different value, following $Y$ there gives a second, independent direction. This is all we need to bound the difference between a function and its mean in terms of $Xu$ and $Yu$.

Local Poincar\'e inequalities for bracket-generating vector fields are well known~\cite[Theorem~11.20]{HK00}; see also \cite[Section~7]{franceschi2022cheeger}. Here we adapt them to get an explicit constant on the whole torus.

\begin{lem}\label{lem:deformed-horizontal-transport}
	Let $f\in C^1(\bbR)$ satisfy $f(x+L)=f(x)+L$ and $|f|\leq K$ on $[0,L]$. Suppose $I_-,I_+\subset(0,L)$ are intervals of positive length such that $f(x_+)-f(x_-)\geq\delta>0$ whenever $x_\pm\in I_\pm$. Then for every real-valued $u\in C^1(M_\ell)$ with mean $\bar u$,
	\begin{equation}\label{eq:transport-L1}
		\|u-\bar u\|_1\leq a\|Xu\|_1+b\|Yu\|_1,
		\qquad a=5L,\quad b=L\,\frac{2\pi+\sqrt{2\pi}K}{2\delta}\left(\frac1{|I_+|}+\frac1{|I_-|}\right),
	\end{equation}
	where the norms are taken on $M_\ell$ with respect to $\mu$.
\end{lem}

\begin{proof}
	For fixed $x$, we can regard $u_x = u(x,\cdot)$ as a function on the torus $F = (\bbR/\sqrt{2\pi}\bbZ)\times(\bbR/2\pi\bbZ)$ with coordinates $(y,z)$. We work on the fundamental domain $[0,L)\times F$, so we do not need $u_L = u_0$ (in general the lattice translation in $x$ also changes $z$). First, since $X = \partial_x$, for any $x,s\in[0,L]$ we have
	\begin{equation}\label{eq:transport-X-slices}
		\|u_x-u_s\|_{L^1(F)}\leq\int_0^L\|(Xu)_t\|_{L^1(F)}\,dt=\|Xu\|_1.
	\end{equation}
	Choose $x_\pm\in I_\pm$ so that $\|(Yu)_{x_\pm}\|_{L^1(F)}\leq\|Yu\|_1/|I_\pm|$; such a choice exists by averaging on each interval. Write $f_\pm=f(x_\pm)$ and $v_\pm=(1,-f_\pm)$. Every translation of $F$ has a representative $v=(s,t)$ with $|s|\leq\sqrt{2\pi}/2$ and $|t|\leq\pi$. Writing $v=r_+v_++r_-v_-$ gives
	\begin{equation}
		r_+=-\frac{t+sf_-}{f_+-f_-},\qquad r_-=\frac{t+sf_+}{f_+-f_-},\qquad
		|r_\pm|\leq\frac{2\pi+\sqrt{2\pi}K}{2\delta}.
	\end{equation}
	Let $\tau_w$ denote translation by $w$ on $F$. At $x_\pm$, integrating $Yu$ along the segment in direction $v_\pm$ and using translation invariance of $dy\,dz$ gives
	\begin{equation}
		\|\tau_{r_\pm v_\pm}u_{x_\pm}-u_{x_\pm}\|_{L^1(F)}\leq |r_\pm|\,\|(Yu)_{x_\pm}\|_{L^1(F)}.
	\end{equation}
	To estimate the same difference at $x$, we compare with $u_{x_\pm}$ at both ends of the segment. By \eqref{eq:transport-X-slices} this adds at most $2\|Xu\|_1$ for each segment. Composing the two translations and using the bounds on $r_\pm$ and $(Yu)_{x_\pm}$, we obtain
	\begin{equation}
		\|\tau_v u_x-u_x\|_{L^1(F)}\leq 4\|Xu\|_1+(b/L)\|Yu\|_1.
	\end{equation}
	Averaging $\tau_v u_x$ over all translations gives the mean $m(x)$ of $u_x$ on $F$. Thus the last estimate, integrated over $x$, gives $\|u-m\|_1\leq 4L\|Xu\|_1+b\|Yu\|_1$. Finally, $|F|\,|m(x)-m(s)|\leq\|u_x-u_s\|_{L^1(F)}\leq\|Xu\|_1$. Averaging in $s$ and integrating in $x$ gives $\|m-\bar u\|_1\leq L\|Xu\|_1$, which proves \eqref{eq:transport-L1}.
\end{proof}

Notice that in our case $f(L)-f(0)=L$, so we can always find such intervals by taking $I_-$ near $0$ and $I_+$ near $L$. Moreover, $X$ and $Y$ are orthonormal, so by Cauchy--Schwarz we have
\begin{equation}
	a|Xu| + b|Yu| \leq \sqrt{a^2+b^2}\,|\nabla_H u|.
\end{equation}
We can thus apply the following proposition with $C = \sqrt{a^2+b^2}$.

\begin{propn}\label{prop:deformed-transport-cheeger}
	Suppose that on the deformed Heisenberg torus $M_\ell$ we have
	\begin{equation}\label{eq:deformed-poincare-hypothesis}
		\|u-\bar u\|_1\leq C\int_{M_\ell}|\nabla_H u|\,d\mu
	\end{equation}
	for every smooth real-valued $u$. Then $h(M_\ell)\geq 1/C$ and
	\begin{equation}\label{eq:deformed-magnetic-bound}
		\lambda_1(\bbT^2_\ell;\nabla_1)\geq\lambda_2(M_\ell)\geq\frac{1}{4C^2}.
	\end{equation}
\end{propn}

\begin{proof}
	Let $S$ be one of the sets in the definition of $h(M_\ell)$ in \eqref{eq:cheeger-closed}. We want to show that $\mu(S) \leq C\sigma(\partial S)$. To see why \eqref{eq:deformed-poincare-hypothesis} gives this, consider the characteristic function $\mathbf{1}_S$. Its mean is $p = \mu(S)/\mu(M_\ell) \leq 1/2$, so
	\begin{equation}
		\|\mathbf{1}_S - p\|_1 = (1-p)\mu(S) + p\,\mu(M_\ell\setminus S)
		= 2(1-p)\mu(S) \geq \mu(S).
	\end{equation}

	To apply \eqref{eq:deformed-poincare-hypothesis}, we approximate $\mathbf{1}_S$ by smooth functions. Since $\partial S$ is piecewise smooth, the horizontal perimeter of $S$ is precisely $\sigma(\partial S)$~\cite[(2.18)--(2.19) and Remark~5.2]{Kluitenberg_2025}. The Meyers--Serrin theorem from Ambrosio, Ghezzi and Magnani~\cite[Theorem~2.4]{Ambrosio_2015}, applied to the pair $(X,Y)$ on the compact manifold $M_\ell$, gives smooth $u_j$ such that
	\begin{equation}
		u_j \longrightarrow \mathbf{1}_S \quad\text{in } L^1(M_\ell), \qquad
		\int_{M_\ell} |\nabla_H u_j|\,d\mu \longrightarrow \sigma(\partial S).
	\end{equation}
	In particular, $\bar u_j \to p$. Applying \eqref{eq:deformed-poincare-hypothesis} to $u_j$ and passing to the limit gives $\mu(S) \leq \|\mathbf{1}_S-p\|_1 \leq C\sigma(\partial S)$, as claimed.

	Taking the infimum of $\sigma(\partial S)/\mu(S)$ now gives $h(M_\ell) \geq 1/C$. By Theorem~\ref{thm:magnetic-main-result},
	\begin{equation}
		\lambda_1(\bbT^2_\ell;\nabla_1) \geq \lambda_2(M_\ell) \geq \tfrac14 h(M_\ell)^2 \geq \frac{1}{4C^2}.
	\end{equation}
\end{proof}

\begin{cor}\label{cor:deformed-transport-cheeger-example}
	Let $M_\ell$ be the deformed Heisenberg torus with $\phi$ as in \eqref{eq:deformed-heisenberg:phi}. Then $h(M_\ell)\geq 1/C_\ell$, where $C_\ell = \sqrt{2\pi\big(25\ell^2+1024(1+\ell^{-1})^2\big)}$, and
	\begin{equation}\label{eq:deformed-magnetic-bound-example}
		\lambda_1(\bbT^2_\ell;\nabla_1)\geq\lambda_2(M_\ell)\geq\frac{1}{8\pi\big(25\ell^2+1024(1+\ell^{-1})^2\big)}.
	\end{equation}
\end{cor}

\begin{proof}
	Take $I_-=(0,L/8)$ and $I_+=(7L/8,L)$. On both intervals $|\sin(2\pi x/L)|\leq\sqrt{2}/2$, so $f(x_+)-f(x_-)\geq L(3/4-\sqrt{2}/\pi)>L/4$. Also $0\leq f\leq L$ on $[0,L]$: the sine is nonnegative on the first half and nonpositive on the second, and $|\phi|\leq L/\pi<L/2$. With $K=L$ and $\delta=L/4$, Lemma~\ref{lem:deformed-horizontal-transport} gives $a=5\sqrt{2\pi}\ell$ and $b=32\sqrt{2\pi}(1+\ell^{-1})$. The result follows from Proposition~\ref{prop:deformed-transport-cheeger} with $C^2=a^2+b^2$.
\end{proof}

\begin{rmk}\label{rmk:deformed-horizontal-transport-L2}
	A careful reader may already have observed that the proof of Lemma~\ref{lem:deformed-horizontal-transport} can be directly modified to obtain an $L^2$ bound.
	Indeed, Cauchy--Schwarz in $x$ gives $\|u_x-u_s\|_{L^2(F)}\leq\sqrt L\,\|Xu\|_2$, and averaging $\|(Yu)_x\|_{L^2(F)}^2$ over $I_\pm$ gives points $x_\pm$ where $\|(Yu)_{x_\pm}\|_{L^2(F)}\leq |I_\pm|^{-1/2}\|Yu\|_2$. As above, for each segment we can compare with the slice at $x_\pm$ at both ends and integrate $Yu$ along the segment on that slice. Averaging over translations and comparing the slice means as in the proof of the lemma, we obtain the Poincar\'e inequality
	\begin{equation}
		\|u-\bar u\|_2\leq 5L\|Xu\|_2+b_2\|Yu\|_2,\qquad
		b_2=\frac{2\pi+\sqrt{2\pi}K}{2\delta}\left(\sqrt{\frac{L}{|I_+|}}+\sqrt{\frac{L}{|I_-|}}\right).
	\end{equation}

	For the intervals in Corollary~\ref{cor:deformed-transport-cheeger-example} we have $b_2=16\sqrt{\pi}(1+\ell^{-1})$. Applying Cauchy--Schwarz and taking the infimum of the Rayleigh quotient over functions of mean zero then gives
	\begin{equation}
		\lambda_1(\bbT^2_\ell;\nabla_1)\geq\lambda_2(M_\ell)\geq\frac{1}{25L^2+b_2^2}
		=\frac{1}{2\pi\big(25\ell^2+128(1+\ell^{-1})^2\big)}.
	\end{equation}
	This improves on \eqref{eq:deformed-magnetic-bound-example} by both obtaining a smaller coefficient for $Yu$ and avoiding the additional factor $1/4$ from the Cheeger inequality.
\end{rmk}

\bibliographystyle{alpha}
\bibliography{bibliography}

\end{document}